\documentclass[10pt]{article}
\usepackage{amsmath}
\usepackage{amsfonts}
\usepackage{graphicx}
\usepackage{xcolor}
\usepackage{amssymb}
\usepackage{subcaption}
\usepackage{comment} 

\newtheorem{theorem}{Theorem}

\newtheorem{proposition}[theorem]{Proposition}
\newenvironment{proof}[1][Proof]{\noindent\textbf{#1.} }{\ \rule{0.5em}{0.5em}}

\newtheorem{lem}{Lemma}
\newtheorem{defn}{Definition}
\newtheorem{rem}{Remark}

\begin{document}

\title{{\huge Analysis and Numerical Approximation of Optimal Control for Wave Equations with Incomplete Data}}
\author{Mouna Abdelli\thanks{Department of Mathematics, Faculty of
Sciences, University of Blida 1 Saad Dahlab,09000 Blida, Algeria,
Laboratory of Mathematics Informatics and Systems (LAMIS),
(abdelli\_mouna@univ-blida.dz)}
\; and \;
Carlos Castro\thanks{Departamento de Matem\'{a}tica e Inform\'{a}tica,
ETSI Caminos, Canales y Puertos, Universidad Politécnica de Madrid,
28040 Madrid, Spain (carlos.castro@upm.es)}}
\date{}
\maketitle

\textbf{Abstract: }
This paper studies optimal control problems governed by the wave equation with incomplete initial data, based on Lions' notions of no-regret and low-regret controls, both at the continuous level and through a spectral Galerkin discretization. In the continuous
setting, we prove the strong convergence of the low-regret controls to
the no-regret one, and, under a regional observability inequality, we
characterize the latter by a singular optimality system whose Lagrange
multiplier lies in the energy space. In the discrete setting, we analyze
the convergence of the discrete low-regret control toward the discrete
no-regret control, derive the optimality system characterizing the
latter, and prove that the discrete low-regret controls converge strongly
to the continuous ones as the number of modes tends to infinity. The
method is illustrated by one-dimensional numerical experiments.                   

\section{Introduction}

The notions of no-regret control and low-regret control were developed
by Lions \cite{4}, \cite{5} to control partial differential
equations with uncertainties (unknown perturbations). According to
Lions, by looking for such a control, one looks for the `best possible
control' $v$ which does `at least as well' and `not much worse in the
worst situation than doing nothing'. The notions were then applied to
control some models with incomplete or missing data; this concept was
previously used in statistics by Savage \cite{3}. Since then, many
works using these concepts have been published in the literature. In
\cite{8}, for example, Nakoulima et al.\ used the same concepts to
control distributed linear systems with missing data. Reference
\cite{8x} provides a generalization of this method for certain
nonlinear distributed systems with missing data. In order to control a
linear population dynamics equation with missing initial data, Jacob
and Omrane applied the concept of no-regret control \cite{9x}. Kenne
et al.\ examined a population dynamics model with age dependence,
spatial structure, and an uncertain birth rate \cite{10x}. By acting
on the system through a localized distributed control, they proved
that the system's state can reach a desired state using the concept of
low-regret control, and showed that the family of low-regret controls
tends to a so-called no-regret control. In \cite{11x},
Baleanu et al. investigated an optimal control problem for a fractional wave
equation involving the fractional Riemann-Liouville derivative and
with a missing initial condition, using the notions of no-regret and
low-regret control. They proved that the low-regret control problem has
a unique solution which converges to the no-regret control. For more
literature on such controls, we refer to \cite{ha},  \cite{gm}, \cite{gm1},
\cite{nak} and the references therein.

The closest work to ours is \cite{nak}, where Nakoulima, Omrane and Velin
develop the low-regret approach in an abstract framework and derive
singular optimality systems for the no-regret control.  Section~4.2 and Remark~10 of \cite{nak}
address Petrowsky and hyperbolic systems with missing initial data, a class
that includes the wave equation considered here. However, the
corresponding result \cite[Theorem~4.3]{nak} is stated without proof, the
multipliers are only shown to belong to unspecified completions of the
 uncertainties spaces, and the convergence of the low-regret controls is
obtained in the weak topology \cite[Theorem~2.8]{nak}.
 
In the present paper, we revisit this problem for a wave equation with a
spatially localized unknown perturbation of the initial data and an
observation at the final time. We prove the strong convergence of the
low-regret controls to the no-regret control. We identify the abstract
hypothesis of \cite{nak} with a regional observability inequality, recently established by Dehman, Ervedoza and Zuazua in \cite{DEZ}. We also show 
that, under this inequality, the Lagrange multiplier associated with the
no-regret constraint lies in the energy space. On the other hand, without
any observability assumption, a singular optimality system still holds,
with a multiplier in a suitable completion, in the spirit of
\cite[Remark~7]{nak}. These results sharpen the continuous theory of \cite{nak} for the wave equation. 

The second contribution of the paper is the numerical approximation of no-regret and low-regret controls, which, to our knowledge, has not been addressed in the literature. We introduce a spectral Galerkin discretization in space, for which the
discrete state and adjoint are exact projections of the continuous ones in the subspace generated by the first $N$ modes of the Laplace operator. More standard discretizations such as finite differences or finite elements may be affected by spurious
high-frequency modes that prevent the uniform observability
of the discrete wave equation with respect to the discretization parameter \cite{Zu05,EZ13}, and the no-regret
constraint, which is an observability-type condition, could inherit the
difficulty. The spectral approximation avoids this
phenomenon \cite{BBL} (see also \cite{AC21} where this method is used to approximate other related control problems under uncertainty, as the averaged control). A first, somewhat unexpected, observation is that the discrete no-regret problem is trivial: for every $N$ the discrete no-regret control vanishes. This is due to fact that the projection on $N$ modes does not preserve
supports, and the range of the projected localized perturbations of the initial data is the whole discrete space. Therefore, no-regret notion does not commute with discretization, and the low-regret
relaxation is the only way to approximate
the no-regret control numerically. We characterize the discrete
low-regret controls by an optimality system and prove that, for each
fixed $\gamma>0$, they converge strongly to the continuous ones as the
number $N$ of modes tends to infinity. Combined with the continuous
results, this yields a sequence $\gamma(N)\to0$ along which the computed
controls converge to the continuous no-regret control. Finally, the
results are illustrated with one-dimensional experiments.
 
\medskip

The paper is organized as follows. In Section~2 we state the problem and
recall the definitions of no-regret and low-regret controls. Section~3 is
devoted to the characterization of both controls in the continuous setting,
the convergence of the low-regret controls as $\gamma\to0$, and the
singular optimality system of the non-regret control. In Section~4 we
introduce the discrete problem and characterize the discrete controls. In
Section~5 we prove the convergence of the discrete low-regret control to
the continuous one as $N\to\infty$. Section~6 contains the numerical
experiments.


\section{Statement of the problem}

Consider a bounded open domain $\Omega$ with smooth boundary
$\partial\Omega$. We set\\
$\Sigma=(0,T)\times\partial\Omega$ and
$Q=\Omega\times(0,T)$. We introduce the following linear wave equation
with a control $v$ acting on an open subset $\omega\subset\Omega$,
\begin{equation}\label{1}
\left\{
\begin{array}{ll}
\dfrac{\partial^{2}y}{\partial t^{2}}-\Delta y=v1_{\omega}, &
\text{in }Q, \\[4pt]
y=0, & \text{on }\Sigma, \\[4pt]
y(x,0)=y_{0}(x)+\chi_{\mathcal{O}}(x)g_0(x),\quad
\dfrac{\partial y}{\partial t}(x,0)=y_{1}(x)+\chi_{\mathcal{O}}(x)g_1(x), &
\text{in }\Omega,
\end{array}
\right.
\end{equation}
where the control satisfies
\[
v\in U:=L^{2}(0,T;L^{2}(\omega)).
\]
Define $G:= H_0^1(\Omega)\times L^2(\Omega)$. The pair $(y_0,y_1)\in G$ is assumed to be known, whereas
$(g_0,g_1)\in G$ is an unknown perturbation of the initial data. Its spatial localization is described by a fixed cutoff function
$\chi_{\mathcal O}\in C_c^\infty(\Omega)$ satisfying
\[
0\le\chi_{\mathcal O}\le1,
\qquad
\chi_{\mathcal O}\equiv1
\quad\text{on }\mathcal O',
\]
where $\mathcal O'\Subset\mathcal O$. Consequently, the unknown perturbation
$(\chi_{\mathcal O}g_0,\chi_{\mathcal O}g_1)$ is supported in
$\mathcal O$.

For fixed $v$, $(g_0,g_1) $ and $(y_0,y_1)$, the wave equation \eqref{1} has a unique solution $y(v,g;t,x)$ in
$C([0,T];H_{0}^{1}(\Omega))\cap C^{1}([0,T];L^{2}(\Omega))$
(see \cite{LM}).

We consider the following control problem with unknown data: Given the initial
data $(y_{0},y_{1})$, the target
$(y_{0,d},y_{1,d})\in G$
and $T>0$, find a control $v$, independently of $g$, such that the
solution $y(v,g;t,x)$ of \eqref{1} satisfies
\begin{equation}\label{eq.22b}
y(v,g;T,x)=y_{0,d},\qquad y_{t}(v,g;T,x)=y_{1,d}.
\end{equation}
A natural way to address this problem is to state it as an optimal control one. To this end, one associates to \eqref{1} the following quadratic
cost functional
\begin{equation}\label{2}
J(v,g)=\frac{1}{2}\|y(T)-y_{0,d}\|_{H_{0}^{1}(\Omega)}^{2}
+\frac{1}{2}\|y_t(T)-y_{1,d}\|_{L^{2}(\Omega)}^{2}
+\frac{M}{2}\|v\|_{U}^{2},
\end{equation}
where $M\in\mathbb{R}_{+}^{\ast}$, and intend to characterize the control $u$ that solves 
\[
\inf_{v\in U}\left( \sup_{g\in H^1_0\times L^2}J(v,g)\right),\quad \quad\text{subject to }\eqref{1}.
\]

Since the state depends affinely on $g$, $\sup_{g\in H^1_0\times L^2}J(v,g)=+\infty$, for any $v\in U$. A natural idea (of Lions \cite{4}) is to search for controls $v$ such
that
\[
 J(v,g)-J(0,g)\leq 0,\quad\forall g\in G,
\]
i.e. controls that are better than doing nothing. This motivates the following definition of no-regret controls.

\begin{defn}
Let $G=H^1_0(\Omega)\times L^2(\Omega)$ and define
\begin{equation}\label{3}
\tilde J(v)=\sup_{g\in G}\big(J(v,g)-J(0,g)\big)\in(-\infty,+\infty],
\qquad v\in U.
\end{equation}
We say that $u\in U$ is a no-regret control for \eqref{1} if
\[
\tilde J(u)\le \tilde J(v)\qquad \forall v\in U,
\]
that is, $u$ is a solution of the min-sup problem
\[
\tilde J(u)=\inf_{v\in U}\,\sup_{g\in G}\big(J(v,g)-J(0,g)\big).
\]
\end{defn}

We observe that we can assume, without loss of generality, that
the known part of the initial data $(y_0,y_1)$ is zero. In fact, by
linearity, when $(y_0,y_1)$ is non-zero, the cost function $J(v,g)$ takes the same values as the one associated with system \eqref{1} where $(y_0,y_1)=(0,0)$ and
target $(\tilde{y}_{0,d},\tilde{y}_{1,d})=(y_{0,d}-z(T,x),
y_{1,d}-z_t(T,x))$, where $z$ is the solution of \eqref{1} with
initial data $(y_0,y_1)$, control $v=0$ and $g=0$.
Therefore, in the rest of the paper, we assume $(y_0,y_1)=(0,0)$.

It is convenient to use the following characterization, which is the
adapted form of \cite[Lemma~2.4]{nak}.

\begin{lem}\label{lem1}
For all $v\in U$ and $g\in G$ we have
\begin{eqnarray}
&& J(v,g)-J(0,g) =J(v,0)-J(0,0) \notag\\
&&\quad -\left\langle g_{0}(x)\chi_{\mathcal{O}}(x),\,
\frac{\partial\zeta_v}{\partial t}(x,0)
\right\rangle_{H_{0}^{1}(\Omega)\times H^{-1}(\Omega)}\notag\\
&&\quad+\int_{\Omega}\chi_{\mathcal{O}}(x) g_{1}(x)\,\zeta_v(x,0)\,dx,
\label{4}
\end{eqnarray}
where  $\zeta_v$ is given by the following backward wave
equation
\begin{equation}\label{5}
\left\{
\begin{array}{ll}
\dfrac{\partial^{2}\zeta_v}{\partial t^{2}}-\Delta\zeta_v=0 &
\text{in }Q,\\[4pt]
\zeta_v=0 & \text{on }\Sigma,\\[4pt]
\zeta_v(x,T)=\dfrac{\partial y}{\partial t}(v,0;T,x),\\[4pt]
\dfrac{\partial\zeta_v}{\partial t}(x,T)=\Delta y(v,0;T,x) &
\text{in }\Omega,
\end{array}
\right.
\end{equation}
which has a unique solution in $C([0,T];L^{2}(\Omega))\cap
C^{1}([0,T];H^{-1}(\Omega))$ \cite{LM}.
\end{lem}

\begin{proof}
It is easy to check that for all $(v,g)\in U\times G$
\begin{eqnarray*}
J(v,g)-J(0,g) &=& J(v,0)-J(0,0)
+\left\langle -\Delta y(v,0;T),\,y(0,g;T)\right\rangle_{H^{-1},H^1_0}\\
&&+\int_{\Omega}\frac{\partial y}{\partial t}(v,0;T,x)\,
\frac{\partial y}{\partial t}(0,g;T,x)\,dx.
\end{eqnarray*}
Multiplying \eqref{1} by the solution to \eqref{5}, integrating on
$Q$, and applying Green's formula,
\begin{eqnarray*}
0 &=& \int_{0}^{T}\int_{\Omega}\left(
\frac{\partial^{2}y}{\partial t^{2}}(0,g;t,x)
-\Delta y(0,g;t,x)\right)\zeta_v(x,t)\,dx\,dt\\
&=& \int_{\Omega}\left[\frac{\partial y}{\partial t}(0,g;t,x)\,
\zeta(x,t)-y(0,g;t,x)\,\frac{\partial\zeta_v}{\partial t}(x,t)
\right]_{0}^{T}dx.
\end{eqnarray*}
Combining the two identities and using the terminal conditions of
$\zeta_v$ yields \eqref{4}.
\end{proof}

An interesting consequence of Lemma~1 is that the no-regret condition can be interpreted as a hidden controllability constraint. In fact, we have the following result.

\begin{proposition}\label{prop:nr}
Let $F(v)=J(v,0)-J(0,0)$ and $\Lambda:U\to G'=H^{-1}(\Omega)\times L^2(\Omega)$,
$\Lambda v=(\chi_{\mathcal O}\partial_t\zeta_v(\cdot,0),\chi_{\mathcal O}\zeta_v(\cdot,0))$ and denote, for $g\in G$ and $a\in G'$,
\[
\langle g,a\rangle_{G,G'}:=-\langle g_0,a_0\rangle_{H^1_0,H^{-1}}+(g_1,a_1)_{L^2(\Omega)},
\]
so that \eqref{4} reads $J(v,g)-J(0,g)=F(v)+\langle g,\Lambda v\rangle_{G,G'}$.
Then, for every $v\in U$,
\[
\tilde J(v)=F(v)\ \text{ if } \Lambda v=0,\qquad \tilde J(v)=+\infty\ \text{ otherwise}.
\]
Consequently there exists a unique no-regret control $u$, characterised as the
unique minimiser of $F$ on the closed subspace $\ker\Lambda$. In particular
$\Lambda u=0$, i.e.\ $\chi_{\mathcal O}\zeta_u(\cdot,0)=\chi_{\mathcal O}\partial_t\zeta_u(\cdot,0)=0$.
\end{proposition}

\begin{proof}
By Lemma~\ref{lem1}, $J(v,g)-J(0,g)=F(v)+\langle g,\Lambda v\rangle_{G, G'}$,
which is affine in $g$; its supremum over $g\in G$ is $F(v)$ if $\Lambda v=0$ and
$+\infty$ otherwise. Hence $u$ is a no-regret control if and only if it minimises
$F$ over $\ker\Lambda$. Since $y(0,0)=0$ we have $\zeta_0=0$, so $0\in\ker\Lambda$
and $\inf_{\ker\Lambda}F\le F(0)=0$. The operator $\Lambda$ is linear and
continuous, so $\ker\Lambda$ is a closed subspace of $U$. On the other hand, $F(v)=\frac12 a(v,v)-L(v)$
with $a$ continuous and coercive, $a(v,v)\ge M\|v\|_U^2$, and $L\in U'$.
The Lax--Milgram theorem on $\ker\Lambda$ gives existence and uniqueness.
\end{proof}

The no-regret control is hard to characterize directly, since $\ker\Lambda$ is not
explicit, and the Lagrange multiplier associated with the constraint $\Lambda v=0$
need not exist in $G$ (see Remark~\ref{rk_noobs} below).
Following Lions \cite{4}, we relax the problem (see also \cite{8}).

\begin{defn}
We say that $u_{\gamma}\in U$ is a low-regret control for \eqref{1}
if $u_{\gamma}$ is a solution of
\begin{equation}\label{6}
\inf_{v\in U}\left(\sup_{g\in G}\left(J(v,g)-J(0,g)
-\frac{\gamma}{2}\left\Vert g\right\Vert_{G}^{2}\right)\right),
\quad\gamma>0.
\end{equation}
\end{defn}

By Lemma~\ref{lem1}, problem \eqref{6} can be written as
\[
\inf_{v\in U}\left(F(v)+\sup_{g\in G}\Big(\langle g,\Lambda v\rangle_{G,G'}
-\frac{\gamma}{2}\|g\|_{G}^{2}\Big)\right).
\]
Thanks to the Legendre transform (see e.g.\ \cite[Chapter~I]{ET}), we have
\begin{equation}\label{eq_leg}
\sup_{g\in G}\Big(\langle g,\Lambda v\rangle_{G,G'}-\frac{\gamma}{2}\|g\|_{G}^{2}\Big)
=\frac{1}{2\gamma}\|\Lambda v\|_{G'}^2
=\frac{1}{2\gamma}\left\Vert{\chi_{\mathcal{O}}}\,
\frac{\partial\zeta_v}{\partial t}(\cdot,0)
\right\Vert_{H^{-1}(\Omega)}^{2}
+\frac{1}{2\gamma}\left\Vert{\chi_{\mathcal{O}}}\,
\zeta_v(\cdot,0)\right\Vert_{L^{2}(\Omega)}^{2},
\end{equation}
the supremum being attained at the worst-case perturbation
\begin{equation}\label{eq_ggamma}
g_\gamma(v)=\Big(-\tfrac1\gamma(-\Delta)^{-1}\big(\chi_{\mathcal O}\partial_t\zeta_v(0)\big),\
\tfrac1\gamma\,\chi_{\mathcal O}\zeta_v(0)\Big).
\end{equation}
Here we have used the fact that $(y_0,y_1)=(0,0)$. Otherwise, $\zeta_v-\zeta_0$
would appear in \eqref{eq_leg} instead of $\zeta_v$.

Hence the low-regret control problem \eqref{6} reduces to the following
minimization problem: Find $u_\gamma \in U$ such that
\begin{equation}\label{7}
J_\gamma(u_\gamma)\leq J_{\gamma}(v), \quad \forall v\in U,
\end{equation}
where
\begin{equation}\label{8}
J_{\gamma}(v)=F(v)+\frac{1}{2\gamma}\|\Lambda v\|_{G'}^2 .
\end{equation}
Note that $F(0)=0$ and $\Lambda 0=0$, since $y(0,0)\equiv0$ and hence
$\zeta_0\equiv0$, so that $J_\gamma(0)=0$ for every $\gamma>0$.

\begin{rem}\label{rem:lagrange}
By Lemma~\ref{lem1}, the no-regret problem
$\inf_v\sup_g\big(F(v)+\langle g,\Lambda v\rangle_{G,G'}\big)$
is the Lagrangian formulation of $\min\{F(v):\Lambda v=0\}$
(Proposition~\ref{prop:nr}), the unknown perturbation $g$ playing the role
of the Lagrange multiplier. The low-regret problem \eqref{6} subtracts
$\frac\gamma2\|g\|_G^2$ from this Lagrangian, which makes it strictly concave
in $g$, and \eqref{8} is a quadratic penalization of the constraint
$\Lambda v=0$, in the spirit of the penalized HUM approach to exact
controllability \cite{GLH,Bo13}, or equivalently, a Tikhonov regularization
of the dual variable. The pair $(u_\gamma,\,g_\gamma(u_\gamma))$ is therefore
the natural approximation of the no-regret control and of its multiplier.
\end{rem}

\section{Characterization of the Low-regret and No-regret control}

In this section we give a characterization of both the low-regret and
no-regret controls and analyze the convergence when $\gamma\to 0$.

Since $(y_0,y_1)=(0,0)$, expanding the squares in \eqref{2} gives
$F(v)=\frac12 a(v,v)-L(v)$, with
\[
  a(v,w)=\bigl(y(v,0;T),y(w,0;T)\bigr)_{H^1_0(\Omega)}
        +\Bigl(\tfrac{\partial y}{\partial t}(v,0;T),\tfrac{\partial y}{\partial t}(w,0;T)\Bigr)_{L^2(\Omega)}
        +M(v,w)_U ,
\]
\[
  L(v)=\bigl(y(v,0;T),y_{0,d}\bigr)_{H^1_0(\Omega)}
      +\Bigl(\tfrac{\partial y}{\partial t}(v,0;T),y_{1,d}\Bigr)_{L^2(\Omega)} .
\]
Both $a$ and $L$ are continuous, because the control-to-state operator
$v\mapsto\bigl(y(v,0;T),\partial_t y(v,0;T)\bigr)$ is linear and continuous
from $U$ into $G$; in particular $L\in U'$. Moreover $a$ is coercive,
$a(v,v)\ge M\|v\|_U^2$, so that $F$ is strictly convex and
$F'(v)=a(v,\cdot)-L\in U'$. Likewise, $\Lambda$ is linear and continuous
from $U$ into $G'$, because the map assigning to each control $v$ the
initial data $(\partial_t\zeta_v(0),\zeta_v(0))$ of the adjoint state is
linear and continuous, and multiplication by $\chi_{\mathcal O}$ is
bounded on $L^2(\Omega)$ and on $H^{-1}(\Omega)$. Hence
\begin{equation}\label{eq:Jquad}
J_\gamma(v)=F(v)+\tfrac1{2\gamma}\|\Lambda v\|_{G'}^2
=\tfrac12\Big(a(v,v)+\tfrac1\gamma\|\Lambda v\|_{G'}^2\Big)-L(v)
\end{equation}
is a continuous, strictly convex and coercive quadratic functional on $U$.

\begin{theorem}
There exists a unique low-regret control $u_{\gamma}$ solution to
\eqref{7}--\eqref{8}.
\end{theorem}

\begin{proof}
By \eqref{eq:Jquad}, $J_\gamma$ is a continuous and coercive quadratic
functional on the Hilbert space $U$, so a minimizing sequence is bounded,
a subsequence converges weakly, and the weak lower semicontinuity of
$J_\gamma$ (which is convex and continuous) shows that the limit is a
minimizer. Uniqueness follows from strict convexity, which comes from the
term $\frac M2\|v\|_U^2$. Equivalently, $u_\gamma$ is the unique solution
of the variational equation $a(u_\gamma,w)+\frac1\gamma(\Lambda u_\gamma,\Lambda w)_{G'}=L(w)$
for all $w\in U$, given by the Lax--Milgram theorem.
\end{proof}

\begin{theorem}\label{th2}
Let $u_\gamma$ be the low-regret control and write $y_\gamma=y(u_\gamma,0)$ and
$\zeta_\gamma=\zeta_{u_\gamma}$. Then $u_\gamma$ is characterized as the unique
solution of the following optimality system:
\begin{equation}
\left\{
\begin{array}{ll}
\partial_t^2 y_{\gamma}-\Delta y_{\gamma}=u_{\gamma}1_{\omega} & \text{in }Q,\\[4pt]
y_{\gamma}=0 & \text{on }\Sigma,\\[4pt]
y_{\gamma}(0)=0,\qquad \partial_t y_{\gamma}(0)=0 & \text{in }\Omega,
\end{array}
\right.
\end{equation}
\begin{equation}
\left\{
\begin{array}{ll}
\partial_t^2\zeta_{\gamma}-\Delta\zeta_{\gamma}=0 & \text{in }Q,\\[4pt]
\zeta_{\gamma}=0 & \text{on }\Sigma,\\[4pt]
\zeta_{\gamma}(T)=\partial_t y_{\gamma}(T),\qquad
\partial_t\zeta_{\gamma}(T)=\Delta y_{\gamma}(T) & \text{in }\Omega,
\end{array}
\right.
\end{equation}
\begin{equation}\label{eq15}
\left\{
\begin{array}{ll}
\partial_t^2\rho_{\gamma}-\Delta\rho_{\gamma}=0 & \text{in }Q,\\[4pt]
\rho_{\gamma}=0 & \text{on }\Sigma,\\[4pt]
\rho_{\gamma}(0)=-\dfrac1\gamma\,\chi_{\mathcal O}(-\Delta)^{-1}\chi_{\mathcal O}\,\partial_t\zeta_{\gamma}(0),\qquad
\partial_t\rho_{\gamma}(0)=\dfrac1\gamma\,\chi_{\mathcal O}^2\,\zeta_{\gamma}(0) & \text{in }\Omega,
\end{array}
\right.
\end{equation}
\begin{equation}\label{eq17}
\left\{
\begin{array}{ll}
\partial_t^2 q_{\gamma}-\Delta q_{\gamma}=0 & \text{in }Q,\\[4pt]
q_{\gamma}=0 & \text{on }\Sigma,\\[4pt]
q_{\gamma}(T)=\partial_t y_{\gamma}(T)+\partial_t\rho_{\gamma}(T)-y_{1,d},\qquad
\partial_t q_{\gamma}(T)=\Delta\big(y_{\gamma}(T)+\rho_{\gamma}(T)-y_{0,d}\big) & \text{in }\Omega,
\end{array}
\right.
\end{equation}
together with the optimality condition
\begin{equation}\label{eq_oc}
q_{\gamma}|_{\omega\times(0,T)}+M u_{\gamma}=0 \qquad\text{in }U.
\end{equation}
\end{theorem}

\begin{proof}
Since $u_{\gamma}$ is the unique minimiser of $J_{\gamma}$, it is
characterized by the first-order optimality condition
\begin{equation}\label{14}
J_{\gamma}'(u_{\gamma})(w)=a(u_\gamma,w)-L(w)
+\frac1\gamma\big(\Lambda u_\gamma,\Lambda w\big)_{G'}=0
\qquad\forall\,w\in U ,
\end{equation}
that is, explicitly,
\begin{eqnarray}
&&\left(y(u_{\gamma},0;T,\cdot)-y_{0,d},\,y(w,0;T,\cdot)\right)_{H_{0}^{1}(\Omega)}
+\left(\frac{\partial y}{\partial t}(u_{\gamma},0;T,\cdot)-y_{1,d},\,
\frac{\partial y}{\partial t}(w,0;T,\cdot)\right)_{L^{2}(\Omega)}
+M(u_{\gamma},w)_{U}\notag\\
&&\quad+\frac{1}{\gamma}\left(
\chi_{\mathcal{O}}\,\frac{\partial\zeta}{\partial t}(u_{\gamma},0),\,
\chi_{\mathcal{O}}\,\frac{\partial\zeta}{\partial t}(w,0)\right)_{H^{-1}(\Omega)}
+\frac{1}{\gamma}\left(\chi_{\mathcal{O}}\,\zeta(u_{\gamma},0),\,
\chi_{\mathcal{O}}\,\zeta(w,0)\right)_{L^{2}(\Omega)}=0 .\label{14b}
\end{eqnarray}

We introduce $\rho_{\gamma}$ as the unique
solution of \eqref{eq15}. Multiplying \eqref{eq15} by the solution to \eqref{5}, integrating on
$Q$, and applying Green's formula:
\begin{eqnarray*}
&&\left(\frac{\partial\rho_{\gamma}}{\partial t}(x,T),\,
\zeta(w,T)\right)_{L^{2}(\Omega)}
-\left\langle\rho_{\gamma}(x,T),\,
\frac{\partial\zeta}{\partial t}(w,T)
\right\rangle_{H_{0}^{1}\times H^{-1}}\\
&=&\left(\frac{\partial\rho_{\gamma}}{\partial t}(x,0),\,
\zeta(w,0)\right)_{L^{2}(\Omega)}
-\left\langle\rho_{\gamma}(x,0),\,
\frac{\partial\zeta}{\partial t}(w,0)
\right\rangle_{H_{0}^{1}\times H^{-1}}.
\end{eqnarray*}
Using the terminal conditions of $\zeta$ and the initial conditions
of $\rho_{\gamma}$, and noting that
\[
\left\langle\rho_{\gamma}(x,T),\,-\Delta y(w,0;T,x)
\right\rangle_{H_{0}^{1}\times H^{-1}}
=\left(\rho_{\gamma}(x,T),\,y(w,0;T,x)\right)_{H_{0}^{1}(\Omega)},
\]
and
\begin{align*}
\frac{1}{\gamma}\left(
\chi_{\mathcal{O}}\,\frac{\partial\zeta}{\partial t}(u_{\gamma},0),\,
\chi_{\mathcal{O}}\,\frac{\partial\zeta}{\partial t}(w,0)\right)_{H^{-1}(\Omega)}
&=\frac{1}{\gamma}\left\langle (-\Delta)^{-1}\chi_{\mathcal{O}}\,
\frac{\partial\zeta}{\partial t}(u_{\gamma},0),\,
\chi_{\mathcal{O}}\,\frac{\partial\zeta}{\partial t}(w,0)
\right\rangle_{H_{0}^{1}\times H^{-1}}\\
&=\frac{1}{\gamma}\left\langle \chi_{\mathcal{O}}(-\Delta)^{-1}\chi_{\mathcal{O}}\,
\frac{\partial\zeta}{\partial t}(u_{\gamma},0),\,
\frac{\partial\zeta}{\partial t}(w,0)
\right\rangle_{H_{0}^{1}\times H^{-1}},
\end{align*}
we obtain for every $w\in U$
\begin{eqnarray}
J_{\gamma}'(u_{\gamma})(w)
&=& \left(y(u_{\gamma},0;T,x)+\rho_{\gamma}(x,T)-y_{0,d},\,
y(w,0;T,x)\right)_{H_{0}^{1}(\Omega)}\notag\\
&&+\left(\frac{\partial y}{\partial t}(u_{\gamma},0;T,x)
+\frac{\partial\rho_{\gamma}}{\partial t}(x,T)-y_{1,d},\,
\frac{\partial y}{\partial t}(w,0;T,x)
\right)_{L^{2}(\Omega)}
+M(u_{\gamma},w)_{U}.\label{16}
\end{eqnarray}

We define another adjoint state $q_{\gamma}=q(u_{\gamma})$ as the
unique solution of \eqref{eq17}.
Multiplying \eqref{eq17} by the solution to \eqref{1}, integrating on
$Q$, and applying Green's formula:
\begin{eqnarray*}
0 &=& \int_{0}^{T}\int_{\omega}q_{\gamma}\,w\,dx\,dt
+\left\langle\Delta\!\left(\rho_{\gamma}(x,T)
+y(u_{\gamma},0;T,x)-y_{0,d}\right),\,
y(w,0;T,x)\right\rangle_{H^{-1}\times H_{0}^{1}}\\
&&-\left(\frac{\partial y}{\partial t}(u_{\gamma},0;T,x)
+\frac{\partial\rho_{\gamma}}{\partial t}(x,T)-y_{1,d},\,
\frac{\partial y}{\partial t}(w,0;T,x)
\right)_{L^{2}(\Omega)}\\
&=& \int_{0}^{T}\int_{\omega}q_{\gamma}\,w\,dx\,dt
+\left(\rho_{\gamma}(x,T)+y(u_{\gamma},0;T,x)-y_{0,d},\,
y(w,0;T,x)\right)_{H_{0}^{1}(\Omega)}\\
&&-\left(\frac{\partial y}{\partial t}(u_{\gamma},0;T,x)
+\frac{\partial\rho_{\gamma}}{\partial t}(x,T)-y_{1,d},\,
\frac{\partial y}{\partial t}(w,0;T,x)
\right)_{L^{2}(\Omega)}.
\end{eqnarray*}
Combining with \eqref{16}, equation \eqref{14} yields \eqref{eq_oc}.
\end{proof}

The previous theorem provides a complete characterization of the
low-regret control through its optimality system. We next analyze the
asymptotic behaviour of the family $\{u_{\gamma}\}_{\gamma>0}$ as
$\gamma\to0$, which allows us to characterize the no-regret control.
Recall from Proposition~\ref{prop:nr} that $u$ is the minimizer of $F$ on
$\ker\Lambda$.

\begin{lem} \label{le2}
The low-regret control $u_{\gamma}$ converges strongly in $U$ to the
no-regret control $u$ as $\gamma\to 0$.
\end{lem}

\begin{proof}
Since $\Lambda u=0$, we have $J_\gamma(u)=F(u)$, and the minimality of
$u_\gamma$ gives
\begin{equation}\label{eq:pen}
  F(u_\gamma)+\tfrac1{2\gamma}\|\Lambda u_\gamma\|_{G'}^2\le F(u),\qquad \gamma>0 .
\end{equation}
As $F(v)\ge\frac M2\|v\|_U^2-\|L\|_{U'}\|v\|_U$, \eqref{eq:pen} shows that
$(u_\gamma)$ is bounded in $U$, and then that
$\|\Lambda u_\gamma\|_{G'}^2\le C\gamma$ and
$\limsup_{\gamma\to0}F(u_\gamma)\le F(u)$.

Let $u^*$ be the weak limit in $U$ of a subsequence of $(u_\gamma)$.
Since $\Lambda$ is linear and continuous, $\Lambda u_\gamma\rightharpoonup\Lambda u^*$
in $G'$, and $\|\Lambda u_\gamma\|_{G'}\to0$ gives $\Lambda u^*=0$, i.e.\
$u^*\in\ker\Lambda$. Since $F$ is convex and continuous, it is weakly
lower semicontinuous, so $F(u^*)\le\liminf F(u_\gamma)\le F(u)$. By the
uniqueness of the minimizer of $F$ on $\ker\Lambda$, $u^*=u$; hence the
whole family converges weakly to $u$ and $F(u_\gamma)\to F(u)$.

As $F$ is quadratic, the exact expansion
\[
  F(u_\gamma)=F(u)+\langle F'(u),u_\gamma-u\rangle_{U',U}+\tfrac12\,a(u_\gamma-u,u_\gamma-u)
\]
holds. The second term tends to zero because $u_\gamma\rightharpoonup u$ in $U$ and $F'(u)\in U'$,
and the left-hand side tends to $F(u)$. Hence $a(u_\gamma-u,u_\gamma-u)\to0$ and the coercivity of
$a$ gives $\frac M2\|u_\gamma-u\|_U^2\to 0$.
\end{proof}

\begin{theorem}\label{th4}
Assume that there exists $C_{\rm obs}>0$ such that every solution $\varphi$ of the
wave equation with homogeneous Dirichlet conditions and initial data
$(\varphi_0,\varphi_1)\in L^2(\Omega)\times H^{-1}(\Omega)$ supported in
$\operatorname{supp}\chi_{\mathcal O}$ satisfies
\begin{equation} \label{eq_oi}
\|\varphi_0\|_{L^2(\Omega)}^2+\|\varphi_1\|_{H^{-1}(\Omega)}^2
\le C_{\rm obs}\int_0^T\!\!\int_\omega |\varphi|^2\,dx\,dt .
\end{equation}
Then, as $\gamma\to0$,
\[
\Big(\rho_\gamma(0),\frac{\partial\rho_\gamma}{\partial t}(0)\Big)\rightharpoonup(\lambda_1,\lambda_2)
\quad\text{weakly in } H^1_0(\Omega)\times L^2(\Omega),
\]
where $\rho_\gamma$ is the solution of \eqref{eq15}. Moreover, the no-regret control $u$
satisfies the optimality system
\[
\left\{
\begin{array}{ll}
\dfrac{\partial^{2}y}{\partial t^{2}}
-\Delta y=u1_{\omega}
& \text{in }Q,\\[4pt]
y=0
& \text{on }\Sigma,\\[4pt]
y(0)=0,\qquad
\dfrac{\partial y}{\partial t}(0)=0
& \text{in }\Omega,
\end{array}
\right.
\]
\[
\left\{
\begin{array}{ll}
\dfrac{\partial^{2}\zeta}{\partial t^{2}}
-\Delta\zeta=0
& \text{in }Q,\\[4pt]
\zeta=0
& \text{on }\Sigma,\\[4pt]
\zeta(T)
=\dfrac{\partial y}{\partial t}(u,0;T),\qquad
\dfrac{\partial\zeta}{\partial t}(T)
=\Delta y(u,0;T)
& \text{in }\Omega,
\end{array}
\right.
\]
\[
\left\{
\begin{array}{ll}
\dfrac{\partial^{2}\rho}{\partial t^{2}}
-\Delta\rho=0
& \text{in }Q,\\[4pt]
\rho=0
& \text{on }\Sigma,\\[4pt]
\rho(0)
=\lambda_{1},\qquad
\dfrac{\partial\rho}{\partial t}(0)
=
\lambda_{2}
& \text{in }\Omega,
\end{array}
\right.
\]
\[
\left\{
\begin{array}{ll}
\dfrac{\partial^{2}q}{\partial t^{2}}
-\Delta q=0
& \text{in }Q,\\[4pt]
q=0
& \text{on }\Sigma,\\[4pt]
q(T)
=
\dfrac{\partial\rho}{\partial t}(T)
+
\dfrac{\partial y}{\partial t}(u,0;T)
-y_{1,d},\\[8pt]
\dfrac{\partial q}{\partial t}(T)
=
\Delta\!\left(
\rho(T)
+y(u,0;T)
-y_{0,d}
\right)
& \text{in }\Omega,
\end{array}
\right.
\]
together with
\[
\chi_{\mathcal O}\,\zeta(0)=0,\qquad \chi_{\mathcal O}\,\frac{\partial\zeta}{\partial t}(0)=0
\quad\text{in }\Omega,
\qquad\qquad
q+Mu=0 \quad\text{in } U.
\]
Furthermore, $(\lambda_1,\lambda_2)$ is the only pair in $H^1_0(\Omega)\times L^2(\Omega)$
supported in $\operatorname{supp}\chi_{\mathcal O}$ for which this system holds.
\end{theorem}

\begin{rem}\label{rk_oi}
Hypothesis \eqref{eq_oi} is the concrete form, for the present problem, of
the abstract hypothesis \cite[(2.7), (4.13)]{nak}. Indeed,  it is equivalent to $\|\Lambda^*g\|_U\ge c\,\|g\|$ for all
data $g$ supported in $\mathcal O$, and $\Lambda^*$ plays the role of the
operator $\mathcal R$ of \cite{nak}.

By a recent result of Dehman, Ervedoza and Zuazua
\cite[Theorem 1.1]{DEZ}, \eqref{eq_oi} holds whenever
$\operatorname{supp}\chi_{\mathcal O}$ is contained in an open set
$\mathcal O_1\subset\Omega$ such that every generalized bicharacteristic ray
issued from $\{t=0\}\times\mathcal O_1$ meets $(0,T)\times\omega$. This is a localized version of the Geometric Control Condition of Bardos,
Lebeau and Rauch \cite{BLR}, which is necessary and sufficient for the
classical observability inequality \cite{BLR,BG}, and which it reduces to
when $\mathcal O_1=\Omega$. It is strictly weaker: in dimension one, with
$\Omega=(-1,1)$, $\omega=(-1,-3/4)\cup(3/4,1)$ and
$\operatorname{supp}\chi_{\mathcal O}\subset(-1/4,1/4)$, it holds for every
$T>1$, whereas the classical observability inequality requires $T>3/2$.
\end{rem}

\begin{proof}
The strong convergence of $u_\gamma$ to $u$ was proved in Lemma \ref{le2}. 
We first find a uniform bound for $\rho_\gamma$.
Since \eqref{eq17} is linear, we can write
$$
q_\gamma=\varphi_\gamma + p_\gamma ,
$$
where $\varphi_\gamma$ is the solution of the homogeneous wave equation with final data
$$
\varphi_\gamma(T)=\frac{\partial \rho_\gamma}{\partial t}(T),\qquad
\frac{\partial\varphi_\gamma}{\partial t}(T)=\Delta\rho_\gamma(T),
$$
and $p_\gamma$ is the solution of the adjoint system to \eqref{1} with final data
$$
p_\gamma(T)=\frac{\partial y}{\partial t}(u_\gamma,0;T)-y_{1,d}, \qquad
\frac{\partial p_\gamma}{\partial t}(T)=\Delta \big(y(u_\gamma,0;T)-y_{0,d}\big).
$$
Since $\frac{\partial^2\rho_\gamma}{\partial t^2}=\Delta\rho_\gamma$, the function
$\frac{\partial \rho_\gamma}{\partial t}$ solves the same problem as $\varphi_\gamma$, so
$\varphi_\gamma=\frac{\partial \rho_\gamma}{\partial t}$. The optimality
condition \eqref{eq_oc} then gives
\begin{equation}\label{eq_th4_2}
\frac{\partial \rho_\gamma}{\partial t} =-p_\gamma - Mu_\gamma \quad \text{in } \omega\times(0,T).
\end{equation}
The map $u_\gamma\mapsto p_\gamma$ is continuous from $U$ into
$L^2(Q)$, and $u_\gamma$ is bounded by Lemma \ref{le2}. Therefore
$$
\left\|\frac{\partial \rho_\gamma}{\partial t}\right\|_{L^2(\omega\times(0,T))}\le C,
$$
with $C$ independent of $\gamma$.

Next we look at the initial data of $\frac{\partial \rho_\gamma}{\partial t}$, which are
$$
\Big(\frac{\partial \rho_\gamma}{\partial t}(0),\ \frac{\partial^2 \rho_\gamma}{\partial t^2}(0)\Big)
=\Big(\frac{\partial \rho_\gamma}{\partial t}(0),\ \Delta\rho_\gamma(0)\Big).
$$
By \eqref{eq15}, both $\rho_\gamma(0)$ and $\frac{\partial\rho_\gamma}{\partial t}(0)$ vanish
outside $\operatorname{supp}\chi_{\mathcal O}$, and so does $\Delta\rho_\gamma(0)$. Hence the
observability inequality \eqref{eq_oi} applies and gives
$$
\left\| \frac{\partial \rho_\gamma}{\partial t}(0)\right\|_{L^2}
+\left\|\Delta \rho_\gamma (0) \right\|_{H^{-1}} \leq C .
$$
Since $\|\Delta v\|_{H^{-1}}=\|v\|_{H^1_0}$ for $v\in H^1_0(\Omega)$, this is equivalent to
$$
\left\| \rho_\gamma (0)\right\|_{H^1_0}+\left\| \frac{\partial \rho_\gamma}{\partial t} (0) \right\|_{L^2} \leq C .
$$
From this bound, we can extract a subsequence such that
$$
\Big(\rho_\gamma (0), \frac{\partial \rho_\gamma}{\partial t} (0)\Big) \rightharpoonup
(\lambda_1,\lambda_2) \quad \text{weakly in } H^1_0(\Omega)\times L^2(\Omega).
$$
The pairs vanishing outside $\operatorname{supp}\chi_{\mathcal O}$ form a closed subspace,
which is therefore weakly closed. Hence $(\lambda_1,\lambda_2)$ is supported in
$\operatorname{supp}\chi_{\mathcal O}$.

Let $y=y(u,0)$, $\zeta$, $\rho$ and $q$ be the solutions of the systems in the statement.
Arguing as above, we get $q=\frac{\partial\rho}{\partial t}+p$, where $p$ is the adjoint
state associated with $u$. The map
$(\rho(0),\frac{\partial\rho}{\partial t}(0))\mapsto\frac{\partial\rho}{\partial t}$ is linear
and continuous from $H^1_0(\Omega)\times L^2(\Omega)$ into $L^2(\omega\times(0,T))$, so
$\frac{\partial\rho_\gamma}{\partial t}\rightharpoonup\frac{\partial\rho}{\partial t}$ weakly in
$L^2(\omega\times(0,T))$. Moreover, $p_\gamma\to p$ in $L^2(Q)$ by Lemma \ref{le2}. Passing to the
limit in \eqref{eq_th4_2}, we obtain $q+Mu=0$ in $U$.

Finally, the conditions $\chi_{\mathcal O}\zeta(0)=0$ and
$\chi_{\mathcal O}\frac{\partial\zeta}{\partial t}(0)=0$ are exactly $\Lambda(u)=0$.

We now prove the uniqueness of $(\lambda_1,\lambda_2)$.
Let $(\lambda_1,\lambda_2)$ and $(\lambda_1',\lambda_2')$ be two pairs supported in
$\operatorname{supp}\chi_{\mathcal O}$ for which the optimality system holds, and let
$\rho,q$ and $\rho',q'$ be the corresponding solutions. Since $u$ is the same in both
systems, $q-q'=\frac{\partial}{\partial t}(\rho-\rho')$ and
$$
\frac{\partial}{\partial t}(\rho-\rho')=-Mu+Mu=0 \quad\text{in } \omega\times(0,T).
$$
The initial data of $\frac{\partial}{\partial t}(\rho-\rho')$ are
$(\lambda_2-\lambda_2',\Delta(\lambda_1-\lambda_1'))$, which are supported in
$\operatorname{supp}\chi_{\mathcal O}$. Then \eqref{eq_oi} implies
$\lambda_2=\lambda_2'$ and $\Delta(\lambda_1-\lambda_1')=0$, so $\lambda_1=\lambda_1'$.

Consequently, every weakly convergent subsequence has the same limit. 
\end{proof}

\begin{rem}\label{rk_noobs}
Without hypothesis \eqref{eq_oi} a singular optimality system still holds,
with the multiplier in a weaker space.
This is the singular optimality system in \cite[Theorem~2.10]{nak}, with the
multiplier in a completion of the space of uncertainties, which is difficult to characterize.
\end{rem}


\section{The discrete No-regret and Low-regret control}

In this section we introduce a suitable discretization of the control
problem \eqref{1} that we use later to find numerical approximations
of the controls.

Let $\{w_k\}_{k\in\mathbb{N}}$ be an orthonormal basis of $L^2(\Omega)$
consisting of eigenfunctions of the Laplace operator with Dirichlet
boundary conditions, $-\Delta_D$, and $\{\lambda_k^2\}_{k\in\mathbb{N}}$
the corresponding eigenvalues, ordered increasingly:
$0<\lambda_1^2\leq \lambda_2^2\leq\cdots$
We define the scaled spaces
\[
\mathcal{H}^{\alpha}=\left\{\sum_{k=1}^{\infty}c_k w_k(x):\;
\sum_{k=1}^{\infty}\lambda_k^{2\alpha}|c_k|^{2}<\infty\right\},
\]
noting that $\mathcal{H}^0=L^2(\Omega)$,
$\mathcal{H}^1=H^1_0(\Omega)$ and $\mathcal{H}^{-1}=H^{-1}(\Omega)$.

We also introduce the finite-dimensional space $X^{N}$ generated by
the first $N$ eigenfunctions,
\[
X^{N}=\left\{\sum_{k=1}^{N}c_{k}w_{k}(x):\;c_{k}\in\mathbb{R}\right\}
\subset\mathcal{H}^{\alpha},\quad\alpha=-1,0,1,
\]
and the projection operator $P^{N}:L^{2}(\Omega)\to X^{N}$ defined by
\[
P^{N}(y)=\sum_{k=1}^{N}y_{k}w_{k}(x)
\quad\text{for }y=\sum_{k=1}^{\infty}y_{k}w_{k}(x).
\]
This operator extends naturally to $\mathcal{H}^{\alpha}$ for
$\alpha=-1,1$, and we still denote it by $P^{N}$.

We also define the following three inner products on $X^N$ and their
associated norms:
\begin{equation}
(y,z)_{0,N}=\sum_{k=1}^{N}y_k z_k,\quad
(y,z)_{1,N}=\sum_{k=1}^{N}\lambda_k^2 y_k z_k,\quad
(y,z)_{-1,N}=\sum_{k=1}^{N}\lambda_k^{-2}y_k z_k,
\end{equation}
with corresponding norms $\|\cdot\|_{0,N}$, $\|\cdot\|_{1,N}$,
$\|\cdot\|_{-1,N}$. These are simply the restrictions to $X^N$ of
the inner products of $L^2(\Omega)$, $H_0^1(\Omega)$ and
$H^{-1}(\Omega)$ respectively. We also note that the discrete duality
product is
\begin{equation}
\langle y,z\rangle_{H^1_0,H^{-1}}=\sum_{k=1}^{N}y_k z_k,
\quad y,z\in X^N.
\end{equation}

Applying the projection operator $P^N$ to system \eqref{1} and using
the fact that the Laplace operator commutes with $P^N$ and leaves
$X^N$ invariant, we obtain the following finite-dimensional system for
$y^N(t)\in X^N$:
\begin{equation}\label{eq.20}
\left\{
\begin{array}{ll}
\partial_t^2 y^{N}-D^{N}y^{N}=P^N (1_\omega v^{N}), & t\in(0,T), \\[4pt]
y^{N}(0)=P^N y_0+P^N\big(\chi_{\mathcal O}\,g_{0}^{N}\big), & \\[4pt]
\partial_t y^{N}(0)=P^N y_1+P^N\big(\chi_{\mathcal O}\,g_{1}^{N}\big), &
\end{array}
\right.
\end{equation}
where $D^N=P^N\Delta|_{X^N}:X^N\to X^N$ and the unknown perturbation is
\[
g^N=(g_0^N,g_1^N)\in G^N:=X^N\times X^N,\qquad
\|g^N\|_{G^N}^2=\|g_0^N\|_{1,N}^2+\|g_1^N\|_{0,N}^2 .
\]
Note that, exactly as in the continuous problem, the perturbation enters
the system only through the cut-off function $\chi_{\mathcal O}$.
 
The controls belong to
\[
U^N=L^2\big(0,T;V^N_\omega\big),\qquad
V^N_\omega=\operatorname{span}\{w_k|_\omega\}_{k\le N},
\]
endowed with the norm of $U$:
\[
\|v^N\|_{U}^2=\int_0^T\!\!\int_\omega |v^N|^2\,dx\,dt
=\int_0^T c(t)^\top \mathbb M^\omega c(t)\,dt,
\qquad \mathbb M^\omega_{jk}=\int_\omega w_j\,w_k\,dx,
\]
for $v^N=\sum_{k\le N}c_k(t)\,w_k|_\omega$. The functions
$w_k|_\omega$, $k\le N$, are linearly independent. Indeed, a finite
combination of Dirichlet eigenfunctions is real analytic in $\Omega$,
and if it vanishes on the open set $\omega$ it vanishes in the connected
set $\Omega$. Hence $\mathbb M^\omega$ is symmetric positive definite.
Moreover $U^N\subset U$ is closed and $\bigcup_N U^N$ is dense in $U$:
any $f\in L^2(\omega)$, extended by zero, is the $L^2(\Omega)$-limit of
finite combinations of the $w_k$, and restriction to $\omega$ is
continuous.
 
As in the continuous case, we assume without loss of generality that
$(y_0,y_1)=(0,0)$, and we write $y^N(v^N,g^N)$ for the solution of
\eqref{eq.20}. Given a target $(y_{0,d},y_{1,d})$ we consider
\[
J^N(v^N,g^N)=\frac{1}{2}\left(
\|y^N(v^N,g^N;T)-P^Ny_{0,d}\|_{1,N}^2
+\|\partial_t y^N(v^N,g^N;T)-P^Ny_{1,d}\|_{0,N}^2
+M\|v^N\|_{U}^2\right),
\]
with $M>0$. Note that here again, $J^N$ is not bounded from above
in $g^N$.  Thus, we introduce both the discrete no regret control and the relaxed low regret one. 

\begin{defn}
We say that $u^N\in U^N$ is a discrete no-regret control for
\eqref{eq.20} if $u^N$ is a solution of
\[
\inf_{v^N\in U^N}\left(\sup_{g^N\in G^N}
(J^N(v^N,g^N)-J^N(0,g^N))\right).
\]
\end{defn}

\begin{defn}
We say that $u_\gamma^N\in U^N$ is a discrete low-regret control for
\eqref{eq.20} if $u_\gamma^N$ is a solution of
\[
\inf_{v^N\in U^N}\left(\sup_{g^N\in G^N}
\left(J^N(v^N,g^N)-J^N(0,g^N)
-\frac{\gamma}{2}\|g^N\|_{G^N}^2\right)\right),\quad\gamma>0.
\]
\end{defn}

Let $\zeta^N_v:(0,T)\to X^N$ be the solution of the backward system
\begin{equation}\label{eq.23}
\left\{
\begin{array}{ll}
\partial_t^2\zeta^N_v-D^N\zeta^N_v=0, & t\in(0,T),\\[4pt]
\zeta^N_v(T)=\partial_t y^N(v^N,0;T), & \\[4pt]
\partial_t\zeta^N_v(T)=D^N y^N(v^N,0;T). &
\end{array}
\right.
\end{equation}
Note that, due to our approximation method, the solution $\zeta^N_v$ of
\eqref{eq.23} coincides with the solution of the continuous system
\eqref{5} with the same terminal data.
Arguing exactly as in the proof of Lemma~\ref{lem1}, and using
$(P^N(\chi_{\mathcal O}g),z)_{0,N}=(g,P^N(\chi_{\mathcal O}z))_{0,N}$
for $g,z\in X^N$, we obtain for all $v^N\in U^N$ and $g^N\in G^N$
\begin{equation}\label{eq:regretN}
\begin{aligned}
J^N(v^N,g^N)-J^N(0,g^N) &= J^N(v^N,0)-J^N(0,0)
-\big(g_0^N,P^N(\chi_{\mathcal O}\partial_t\zeta^N_v(0))\big)_{0,N} \\
&\quad+\big(g_1^N,P^N(\chi_{\mathcal O}\zeta^N_v(0))\big)_{0,N}.
\end{aligned}
\end{equation}
Define the linear operator
\[
\Lambda^N v^N=\bigl(P^N(\chi_{\mathcal O}\partial_t\zeta^N_{v}(0)),\,
P^N(\chi_{\mathcal O}\zeta^N_v(0))\bigr)\in Y^N,
\qquad
Y^N:=(X^N,\|\cdot\|_{-1,N})\times(X^N,\|\cdot\|_{0,N}),
\]
and $F^N(v)=J^N(v,0)-J^N(0,0)$. Then \eqref{eq:regretN} reads
$J^N(v^N,g^N)-J^N(0,g^N)=F^N(v^N)+\langle g^N,\Lambda^Nv^N\rangle$, which
is affine in $g^N$, and arguing exactly as in the continuous case we get:
\begin{itemize}
\item the discrete no-regret control $u^N$ exists, is unique, and is
the minimiser of $F^N$ on $\ker\Lambda^N$;
\item by the Legendre transform, the discrete low-regret control
$u^N_\gamma$ exists, is unique, and is the minimiser over $U^N$ of
\begin{equation}\label{r1}
J_\gamma^N(v^N)=F^N(v^N)+\frac{1}{2\gamma}\|\Lambda^N v^N\|_{Y^N}^2
= F^N(v^N)+\tfrac{1}{2\gamma}\Bigl(\bigl\|P^N(\chi_{\mathcal{O}}\partial_t\zeta^N_v(0))\bigr\|_{-1,N}^2
+\bigl\|P^N(\chi_{\mathcal{O}}\zeta^N_v(0))\bigr\|_{0,N}^2\Bigr).
\end{equation}
\end{itemize}

In contrast with the continuous case, where $\ker\Lambda$ is a large
subspace of $U$, the discrete no-regret problem turns out to be trivial.

\begin{lem}\label{lem:uN_zero}
For every $N$, the discrete no-regret control is $u^N=0$.
\end{lem}

\begin{proof}
Let $z\in X^N$ satisfy $P^N(\chi_{\mathcal O}z)=0$. Since $P^N$ is the
orthogonal projection of $L^2(\Omega)$ onto $X^N$ and $z\in X^N$,
\[
0=(P^N(\chi_{\mathcal O}z),z)_{L^2(\Omega)}
 =(\chi_{\mathcal O}z,z)_{L^2(\Omega)}
 =\int_\Omega\chi_{\mathcal O}|z|^2\,dx ,
\]
so $z$ vanishes on the open set $\{\chi_{\mathcal O}>0\}$. As $z$ is a finite
combination of eigenfunctions, hence real analytic in $\Omega$, $z\equiv0$.
Applied to $z=\zeta^N_v(0)$ and $z=\partial_t\zeta^N_v(0)$, this shows that
$\Lambda^Nv=0$ is equivalent to $\zeta^N_v(0)=\partial_t\zeta^N_v(0)=0$,
hence to $\zeta^N_v\equiv0$ on $[0,T]$, and by the terminal conditions in
\eqref{eq.23} and the invertibility of $D^N$, to
$y^N(v,0;T)=\partial_ty^N(v,0;T)=0$. For such $v$,
$F^N(v)=\frac M2\|v\|_U^2$, whose unique minimiser is $v=0$.
\end{proof}

Consequently, the no-regret control $u$ cannot
be approximated by the discrete no-regret controls, and the low-regret
relaxation is  necessary at the discrete level:
$u$ will be approximated by the discrete low-regret controls $u^N_\gamma$,
with $N\to\infty$ first and $\gamma\to0$ afterwards (see
Remark~\ref{rem:diagonal} below). \begin{theorem}\label{th_disc_lr}
The discrete low-regret control $u_\gamma^N$ is characterised by the
optimality system of Theorem~\ref{th2}, with the following changes:
\begin{itemize}
\item $\Delta$ is replaced by $D^N$, the control term $u_\gamma 1_\omega$
by $P^N(1_\omega u^N_\gamma)$, and all unknowns take values in $X^N$;
\item $y_{0,d},y_{1,d}$ are replaced by $P^Ny_{0,d},P^Ny_{1,d}$;
\item the initial conditions in \eqref{eq15} are replaced by
\begin{equation}\label{eq_rhoN}
\begin{aligned}
\rho^N_\gamma(0)&=-\frac1\gamma\,P^N\Big(\chi_{\mathcal O}\,(-D^N)^{-1}P^N\big(\chi_{\mathcal O}\,\partial_t\zeta^N_\gamma(0)\big)\Big),\\
\partial_t\rho^N_{\gamma}(0)&=\frac1\gamma\,P^N\Big(\chi_{\mathcal O}\,P^N\big(\chi_{\mathcal O}\,\zeta^N_\gamma(0)\big)\Big),
\end{aligned}
\end{equation}
\end{itemize}
together with the optimality condition $q^N_\gamma|_\omega+Mu^N_\gamma=0$
in $U^N$. Note that $q^N_\gamma(t)\in X^N$, so that
$q^N_\gamma|_\omega\in U^N$.
\end{theorem}

\begin{rem}\label{rem:gamma_to_zero_N}
Arguing as in Lemma~\ref{le2}, for fixed $N$ the discrete low-regret
controls converge to the discrete no-regret control as $\gamma\to0$,
which by Lemma~\ref{lem:uN_zero} means $u^N_\gamma\to0$ in $U$. Thus the
limit $\gamma\to0$ at fixed $N$ carries no information on the continuous
no-regret control $u$: the relevant limit is $N\to\infty$ at fixed
$\gamma$, which is the object of the next section, followed by
$\gamma\to0$. Note also that, by \eqref{eq_rhoN}, the initial data of
$\rho^N_\gamma$ are not supported in $\operatorname{supp}\chi_{\mathcal O}$,
since $P^N$ does not preserve supports.
\end{rem}

\section{Convergence of the discrete low-regret control}
\label{sec:convergence}

In this section $\gamma>0$ is fixed and we prove that the discrete
low-regret control $u^N_\gamma$ converges strongly to the continuous one
$u_\gamma$ as $N\to\infty$. The argument is the usual one for the
convergence of minimizers (a lower bound along weakly convergent discrete
sequences and a recovery sequence), simplified by two features of the
spectral discretization: the discrete quantities are exact projections of
the continuous ones, and the functionals are quadratic.

We first introduce some notation.
For $v\in U$ let
\begin{equation} \label{eq_Psi}
\Psi(v)=\big(y(v,0;T),\,\partial_t y(v,0;T)\big)\in G,
\qquad
\Xi(v)=\big(\partial_t\zeta_v(0),\,\zeta_v(0)\big)\in G',
\end{equation}
where $\zeta_v$ solves \eqref{5}, and let
$M_\chi(a_0,a_1)=(\chi_{\mathcal O}a_0,\chi_{\mathcal O}a_1)$, so that
$\Lambda v=M_\chi\Xi(v)$. Since $(y_0,y_1)=(0,0)$, $\Psi$ and $\Xi$ are
linear, and they are continuous from $U$ into $G$ and $G'$ respectively
(Section~3). Since $\chi_{\mathcal O}\in W^{1,\infty}(\Omega)$,
multiplication by $\chi_{\mathcal O}$ is bounded on $H^1_0(\Omega)$, hence by
duality on $H^{-1}(\Omega)$, and $M_\chi$ is bounded on $G'$. Up to the
additive constants $-J(0,0)$ and $-J^N(0,0)$, which play no role in the
minimization, the functionals of \eqref{8} and \eqref{r1} read
\begin{align}
\mathcal J_\gamma(v)&=\tfrac12\|\Psi(v)-y_d\|_G^2+\tfrac M2\|v\|_U^2
+\tfrac1{2\gamma}\|\Lambda v\|_{G'}^2, && v\in U, \label{eq:Jcal}\\
\mathcal J^N_\gamma(v)&=\tfrac12\|\Psi^N(v)-P^Ny_d\|_G^2+\tfrac M2\|v\|_U^2
+\tfrac1{2\gamma}\|\Lambda^N v\|_{G'}^2, && v\in U^N, \label{eq:JcalN}
\end{align}
where $\Psi^N$, $\Xi^N$ and $\Lambda^N v=P^NM_\chi\Xi^N(v)$ are the discrete
analogues of \eqref{eq_Psi} defined by \eqref{eq.20} and \eqref{eq.23}.
Note that the discrete systems make sense for every $v\in U$, not only
for $v\in U^N$, so that $\Psi^N$, $\Xi^N$ and $\Lambda^N$ are in fact
defined on all of $U$. Both functionals are continuous, strictly
convex and coercive ($M>0$), so $u_\gamma$ and $u^N_\gamma$ are their unique
minimisers over $U$ and $U^N$. Recall from Section~4 that $U^N\subset U$ is a
closed subspace, that $\bigcup_NU^N$ is dense in $U$, and denote by $\Pi^N$
the orthogonal projection of $U$ onto $U^N$.

We first establish two auxiliary lemmas.

\begin{lem}\label{lem:commutation}
For every $v\in U$,
\[
y^N(v,0)=P^Ny(v,0),\qquad \zeta^N_v=P^N\zeta_v,
\]
and hence $\Psi^N(v)=P^N\Psi(v)$, $\Xi^N(v)=P^N\Xi(v)$ and
$\Lambda^Nv=P^NM_\chi P^N\Xi(v)$.
\end{lem}

\begin{proof}
Testing \eqref{1} against $w_k$ shows that the $k$-th Fourier coefficient
of $y(v,0)$ solves $y_k''+\lambda_k^2y_k=(1_\omega v,w_k)_{L^2}$,
$y_k(0)=y_k'(0)=0$, which for $k\le N$ is precisely the $k$-th equation of
\eqref{eq.20}; hence $y^N(v,0)=P^Ny(v,0)$. The final data of $\zeta^N_v$
are then $P^N\partial_ty(v,0;T)=P^N\zeta_v(T)$ and
$D^NP^Ny(v,0;T)=P^N\Delta y(v,0;T)=P^N\partial_t\zeta_v(T)$, and the same
argument gives $\zeta^N_v=P^N\zeta_v$.
\end{proof}

\begin{lem}[Stability of $P^N$]\label{lem:projector}
Let $H$ be a Hilbert space and $(P^N)$ orthogonal projections with
$P^Nx\to x$ for every $x\in H$. If $a_N\rightharpoonup a$ weakly in $H$ then
$P^Na_N\rightharpoonup a$ weakly; if $a_N\to a$ strongly then $P^Na_N\to a$
strongly.
\end{lem}

\begin{proof}
For $\phi\in H$, $(P^Na_N,\phi)=(a_N,\phi)+(a_N,(P^N-I)\phi)$, and the last
term tends to $0$ because $(a_N)$ is bounded and $(I-P^N)\phi\to0$. For the
strong statement, $\|P^Na_N-a\|\le\|a_N-a\|+\|(I-P^N)a\|$.
\end{proof}

Since $P^N$ is an orthogonal projection in every $\mathcal H^\alpha$ with
$P^Nx\to x$ for every $x\in\mathcal H^\alpha$, hence in $G$ and in $G'$,
the two lemmas combine as follows. Let $v^N\in U^N$ and $v\in U$. If
$v^N\rightharpoonup v$ weakly in $U$, then $\Psi(v^N)\rightharpoonup\Psi(v)$
and $\Xi(v^N)\rightharpoonup\Xi(v)$ by linearity and continuity, and applying
Lemma~\ref{lem:projector} (twice for $\Lambda^N$, with the bounded operator
$M_\chi$ in between),
\begin{equation}\label{eq:weakcons}
\begin{gathered}
\Psi^N(v^N)-P^Ny_d\rightharpoonup\Psi(v)-y_d\ \text{ in }G,\\
\Lambda^Nv^N=P^NM_\chi P^N\Xi(v^N)\rightharpoonup M_\chi\Xi(v)=\Lambda v\ \text{ in }G'.
\end{gathered}
\end{equation}
If $v^N\to v$ strongly in $U$, both convergences in \eqref{eq:weakcons} are
strong.

\begin{theorem}\label{thm:convergence}
For each fixed $\gamma>0$,
\[
u^N_\gamma\longrightarrow u_\gamma\ \text{ strongly in }U
\qquad\text{and}\qquad
J^N_\gamma(u^N_\gamma)\longrightarrow J_\gamma(u_\gamma),
\qquad N\to\infty.
\]
\end{theorem}

\begin{proof} Since $J^N_\gamma$ and $\mathcal J^N_\gamma$ differ by the constant
$J^N(0,0)$, and similarly for $J_\gamma$ and $\mathcal J_\gamma$, it
suffices to prove the statement for $\mathcal J^N_\gamma$ and
$\mathcal J_\gamma$, except for the last claim.

\emph{Step 1: lower bound.} We claim that
\begin{equation}\label{eq:liminf}
\mathcal J_\gamma(u_\gamma)\le\liminf_{N\to\infty}\mathcal J^N_\gamma(u^N_\gamma).
\end{equation}
First, $(u^N_\gamma)$ is bounded in $U$: since $0\in U^N$,
$\Psi^N(0)=0$ and $\Lambda^N0=0$,
\[
\tfrac M2\|u^N_\gamma\|_U^2\le\mathcal J^N_\gamma(u^N_\gamma)
\le\mathcal J^N_\gamma(0)=\tfrac12\|P^Ny_d\|_G^2\le\tfrac12\|y_d\|_G^2 .
\]
Take a subsequence, still denoted $(u^N_\gamma)$, along which
$\mathcal J^N_\gamma(u^N_\gamma)$ converges to the $\liminf$ in
\eqref{eq:liminf}. Then, up to a further subsequence,
$u^N_\gamma\rightharpoonup u^*$ weakly in $U$ for some $u^*\in U$. By
\eqref{eq:weakcons} with $v^N=u^N_\gamma$ and the weak lower semicontinuity
of the norms of $G$, $U$ and $G'$,
$\mathcal J_\gamma(u^*)\le\liminf\mathcal J^N_\gamma(u^N_\gamma)$ along that
subsequence, and $\mathcal J_\gamma(u_\gamma)\le\mathcal J_\gamma(u^*)$ by
minimality of $u_\gamma$. This is \eqref{eq:liminf}.

\emph{Step 2: recovery sequence.} Let $w^N=\Pi^Nu_\gamma\in U^N$. By density
of $\bigcup_NU^N$, $w^N\to u_\gamma$ strongly in $U$, so the strong version of
\eqref{eq:weakcons} gives $\Psi^N(w^N)-P^Ny_d\to\Psi(u_\gamma)-y_d$ in $G$
and $\Lambda^Nw^N\to\Lambda u_\gamma$ in $G'$. Hence
\begin{equation}\label{eq:recovery}
\mathcal J^N_\gamma(w^N)\longrightarrow\mathcal J_\gamma(u_\gamma).
\end{equation}

\emph{Step 3: conclusion.} $\mathcal J^N_\gamma$ is quadratic on $U^N$, so
that the second order Taylor expansion at $u_\gamma^N$ is exact, and its
first derivative vanishes at the minimizer $u_\gamma^N$. Therefore, for
every $w\in U^N$,
\begin{align*}
\mathcal J^N_\gamma(w)-\mathcal J^N_\gamma(u^N_\gamma)
&=\tfrac12\|\Psi^N(w-u^N_\gamma)\|_G^2+\tfrac M2\|w-u^N_\gamma\|_U^2
+\tfrac1{2\gamma}\|\Lambda^N(w-u^N_\gamma)\|_{G'}^2\\
&\ge\tfrac M2\|w-u^N_\gamma\|_U^2 .
\end{align*}
Taking $w=w^N$ and using \eqref{eq:recovery} and \eqref{eq:liminf},
\[
\limsup_{N\to\infty}\tfrac M2\|w^N-u^N_\gamma\|_U^2
\le\lim_{N\to\infty}\mathcal J^N_\gamma(w^N)-\liminf_{N\to\infty}\mathcal J^N_\gamma(u^N_\gamma)
\le\mathcal J_\gamma(u_\gamma)-\mathcal J_\gamma(u_\gamma)=0 .
\]
Therefore $\|u^N_\gamma-u_\gamma\|_U\le\|u^N_\gamma-w^N\|_U+\|w^N-u_\gamma\|_U\to0$.
Finally, $\mathcal J^N_\gamma(u^N_\gamma)\le\mathcal J^N_\gamma(w^N)$ by
minimality, so \eqref{eq:recovery} and \eqref{eq:liminf} give
$\mathcal J^N_\gamma(u^N_\gamma)\to\mathcal J_\gamma(u_\gamma)$; since
$J^N(0,0)=\frac12\|P^Ny_d\|_G^2\to\frac12\|y_d\|_G^2=J(0,0)$, the same holds
for $J^N_\gamma(u^N_\gamma)$ and $J_\gamma(u_\gamma)$.
\end{proof}

\begin{rem}
The proof uses the structure of the discretization only through
\eqref{eq:weakcons} and the density of $\bigcup_NU^N$ in $U$: any
discretization for which $\Psi^N$ and $\Lambda^N$ are consistent with $\Psi$
and $\Lambda$ in the sense of \eqref{eq:weakcons} gives the same result. For
the spectral Galerkin method \eqref{eq:weakcons} is immediate from the
commutation Lemma~\ref{lem:commutation}; for finite elements or finite
differences it is a genuine question, related to the spurious high-frequency
modes of these schemes \cite{Zu05,EZ13}.
\end{rem}

\begin{rem}\label{rem:diagonal}
Lemma~\ref{le2} and Theorem~\ref{thm:convergence} give the convergences
\[
u^N_\gamma\xrightarrow[N\to\infty]{}u_\gamma\xrightarrow[\gamma\to0]{}u .
\]
By a standard diagonal argument, there exists a sequence $\gamma(N)\to0$
such that $u^N_{\gamma(N)}\to u$ strongly in $U$ as $N\to\infty$. Hence the discrete low-regret
controls, which are what is actually computed, approximate the continuous
no-regret control, although no rate for $\gamma(N)$ is obtained. The order
of the limits matters: by Lemma~\ref{lem:uN_zero} and
Remark~\ref{rem:gamma_to_zero_N}, the limit $\gamma\to0$ at fixed $N$
gives $u^N=0$.
\end{rem}

%
\newcommand{\todo}[1]{\textcolor{red}{#1}}

\section{Numerical experiments}
\label{sec:numerics}

Throughout this section $\Omega=(0,1)$, $\omega=(0.5,0.9)$, $T=2.5$,
$y_0=y_1=0$, $M=10^{-8}$, and the target is
\[
y_{0,d}(x)=30\Big(-\big(x-\tfrac12\big)^4+\tfrac18\big(x-\tfrac12\big)^2+\tfrac1{32}\Big),
\qquad y_{1,d}=0,
\qquad \|y_d\|_G=3.785 .
\]
The cut-off $\chi_{\mathcal O}$ is a smooth plateau equal to $1$ on
$\mathcal O$ with transition layers of width $0.01$, so that
$\operatorname{supp}\chi_{\mathcal O}$ exceeds $\mathcal O$ by $0.01$ on
each side. The control weight $M=10^{-8}$ makes the functional essentially
a pure tracking functional. Note that both the global geometric control
condition ($T>1$) and the regional one of Remark~\ref{rk_oi} hold for every
$\mathcal O$ considered, so hypothesis \eqref{eq_oi} is satisfied.

The discrete problems of Section~4 are solved exactly, with no iterative
method. Indeed, the optimality condition $q^N_\gamma|_\omega+Mu^N_\gamma=0$
of Theorem~\ref{th_disc_lr}, together with the fact that $q^N_\gamma$ solves
a free wave equation, shows that the discrete low-regret control has the
explicit form
\[
u^N_\gamma(t)=\sum_{k\le N}\big(a_k\cos\lambda_k(T-t)+b_k\sin\lambda_k(T-t)\big)\,w_k|_\omega ,
\]
so that $J^N_\gamma$ restricted to this $2N$-dimensional space is a
quadratic function of $(a,b)\in\mathbb R^{2N}$ whose minimiser solves a
$2N\times2N$ linear system. The same holds for the \emph{standard
control} $u_{\rm std}$, obtained assuming that the initial data are
exactly known (that is, $\gamma=\infty$), which is the minimiser of
$J^N(\cdot,0)$. According to Lemma~\ref{lem:uN_zero} the discrete
no-regret control is $u^N=0$ and is not computed; the values of $\gamma$
used below are far above the level at which $u^N_\gamma$ starts to
collapse towards $0$ (which, for $N=30$, is $\gamma\sim10^{-14}$, the
square of the smallest singular value of $\Lambda^N$), so that the
computed controls are in the regime described by
Remark~\ref{rem:diagonal}, in which $u^N_\gamma$ approximates $u_\gamma$
and hence $u$.

By Lemma~\ref{lem1} and the Cauchy--Schwarz
inequality, the worst case of the regret over perturbations of size $\rho$
is explicit,
\begin{equation}\label{eq:line}
\sup_{\|g\|_G\le\rho}\big(J(v,g)-J(0,g)\big)
=\big[J(v,0)-J(0,0)\big]+\rho\,\|\Lambda v\|_{G'} ,
\end{equation}
a straight line in $\rho$ whose intercept is the nominal gain over doing
nothing (negative) and whose slope $\|\Lambda v\|_{G'}$ measures the
sensitivity of the control to the unknown data. The control is no-regret
precisely when the line is horizontal. Its crossing with the level $0$
defines the threshold
\[
\rho^*(v)=-\frac{J(v,0)-J(0,0)}{\|\Lambda v\|_{G'}} :
\]
for perturbations with $\|g\|_G<\rho^*$ the control is guaranteed to do
better than $v=0$; above it some perturbation makes it worse. In the
discrete setting $\|\Lambda^Nv\|_{Y^N}$ replaces $\|\Lambda v\|_{G'}$.

\subsection{Experiment 1: a small uncertainty region}

We take $\mathcal O=(0.1,0.15)$ and $N=30$. We compare the standard
control $u_{\rm std}$ with the low-regret controls $u_\gamma^N$ for
decreasing $\gamma$.

\begin{figure}[htbp]
  \centering
  \includegraphics[width=\linewidth]{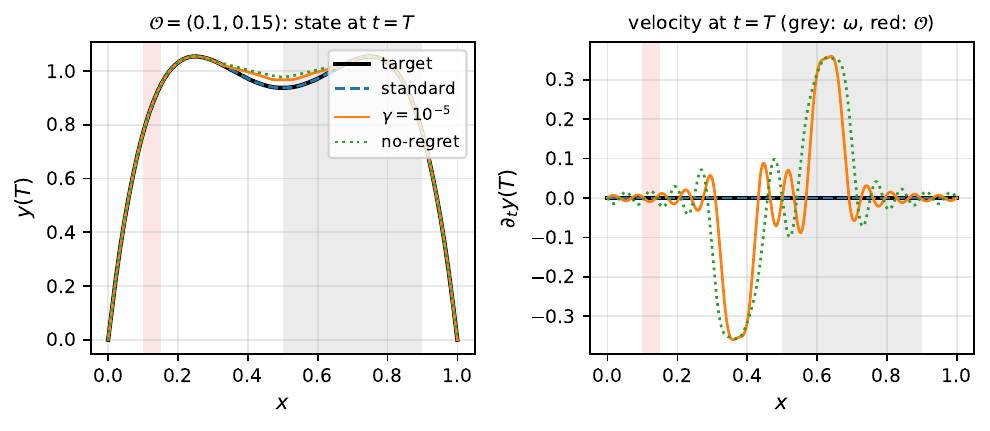}
  \caption{Experiment 1. Left: target and controlled solutions at $t=T$
    with the standard control and with the low-regret control for
    $\gamma=10^{-5}$. Right: the same for the velocity.}
  \label{fig:exp1_state}
\end{figure}

Figure~\ref{fig:exp1_state} shows the final state and velocity under the
standard and the low-regret control with $\gamma=10^{-5}$ in the unperturbed
situation $g=0$: the standard control reproduces the target, while
$u_\gamma^N$ shows a visible discrepancy. Table~\ref{tab:exp1} quantifies the
trade-off. Along the family, the relative tracking error grows from $0$ to
$5.2\%$ and the nominal gain decreases by $0.28\%$ only, while the
sensitivity $\|\Lambda^Nu\|$ decreases by a factor $2\cdot10^3$ and the
threshold $\rho^*$ grows from $44$ to $9\cdot10^4$. The standard control is
already safe for perturbations up to $\rho^*=44.3$, about twelve times the
energy of the target, so in this configuration robustness is cheap but only
needed for large perturbations. Note also that the norm of the control is
almost unchanged along the family: the robust correction is a small
modification of the standard control.

\begin{table}[htbp]
  \centering
  \begin{tabular}{lccccc}
    \hline
    control & $\|y(T)-y_d\|_G/\|y_d\|_G$ & $\|u\|_U$ & $\|\Lambda^Nu\|_{Y^N}$ & $J(u,0)-J(0,0)$ & $\rho^*$ \\
    \hline
    standard          & $0.0000$ & $5.068$ & $1.618\cdot10^{-1}$ & $-7.1635$ & $44.26$ \\
    $\gamma=10^{0}$   & $0.0212$ & $5.064$ & $8.480\cdot10^{-2}$ & $-7.1602$ & $84.43$ \\
    $\gamma=10^{-2}$  & $0.0485$ & $5.061$ & $4.527\cdot10^{-3}$ & $-7.1466$ & $1579$ \\
    $\gamma=10^{-5}$  & $0.0524$ & $5.060$ & $7.626\cdot10^{-5}$ & $-7.1438$ & $9.368\cdot10^{4}$ \\
    \hline
  \end{tabular}
  \caption{Experiment 1, $\mathcal O=(0.1,0.15)$, $N=30$. Relative distance to
    the target at $t=T$, norm of the control, worst-case sensitivity
    (slope of \eqref{eq:line}), nominal gain over passivity (intercept) and
    threshold $\rho^*$.}
  \label{tab:exp1}
\end{table}

\begin{figure}[htbp]
  \centering
  \includegraphics[width=\linewidth]{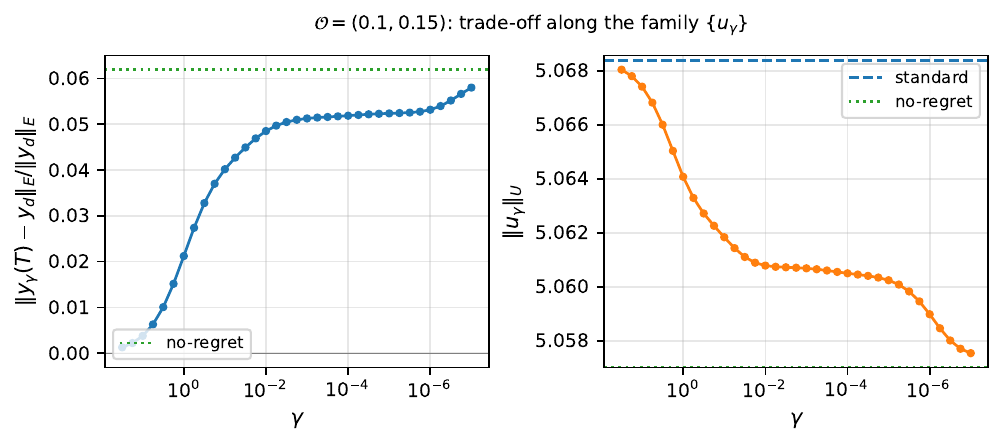}
  \caption{Experiment 1. Distance to the target (left) and norm of the
    control (right) along the family $\{u_\gamma\}$.}
  \label{fig:exp1_pareto}
\end{figure}

\begin{figure}[htbp]
  \centering
  \includegraphics[width=0.6\linewidth]{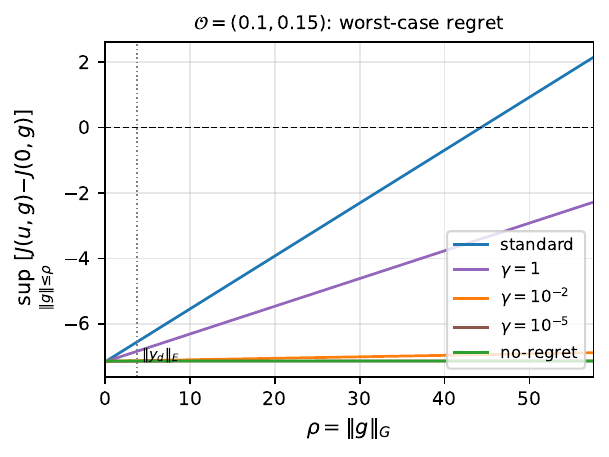}
  \caption{Experiment 1. Worst-case regret \eqref{eq:line} as a function
    of the size $\rho$ of the perturbation for the controls of
    Table~\ref{tab:exp1}; the dashed line is the level $0$ and its crossing
    with each line is $\rho^*$.}
  \label{fig:exp1_lines}
\end{figure}

Figure~\ref{fig:exp1_lines} displays the lines \eqref{eq:line} for the
controls of Table~\ref{tab:exp1} together with the level $0$, and
Figure~\ref{fig:exp1_pareto} the distance to the target and the norm of the
control along the family $\{u_\gamma\}$, which is the Pareto frontier of
the trade-off between nominal performance and robustness.

\subsection{Experiment 2: a large uncertainty region}

\begin{figure}[htbp]
  \centering
  \includegraphics[width=0.6\linewidth]{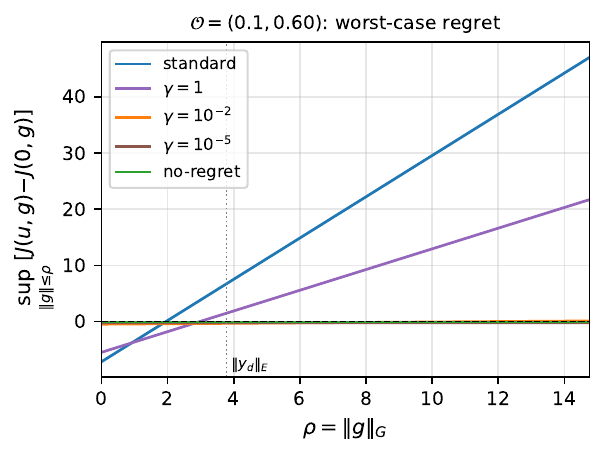}
  \caption{Experiment 2. Worst-case regret \eqref{eq:line} against $\rho$;
    the standard control crosses the level $0$ at $\rho^*=1.95$, below
    $\|y_d\|_G$ (dotted vertical line).}
  \label{fig:exp2_lines}
\end{figure}

We now take $\mathcal O=(0.1,0.6)$, ten times longer and overlapping the
control region, with all other data as before. Table~\ref{tab:exp2} shows
a completely different regime. The standard control, which is the same as
in Experiment~1 since it ignores $\mathcal O$, is now much more
sensitive, $\|\Lambda^Nu_{\rm std}\|=3.67$, and its threshold drops to
$\rho^*=1.95$, below the energy of the target: a perturbation of the
initial data of the same size as the target makes the controlled cost
worse than doing nothing. Here the robust correction is important
(Figure~\ref{fig:exp2_lines}).

\begin{figure}[htbp]
  \centering
  \includegraphics[width=\linewidth]{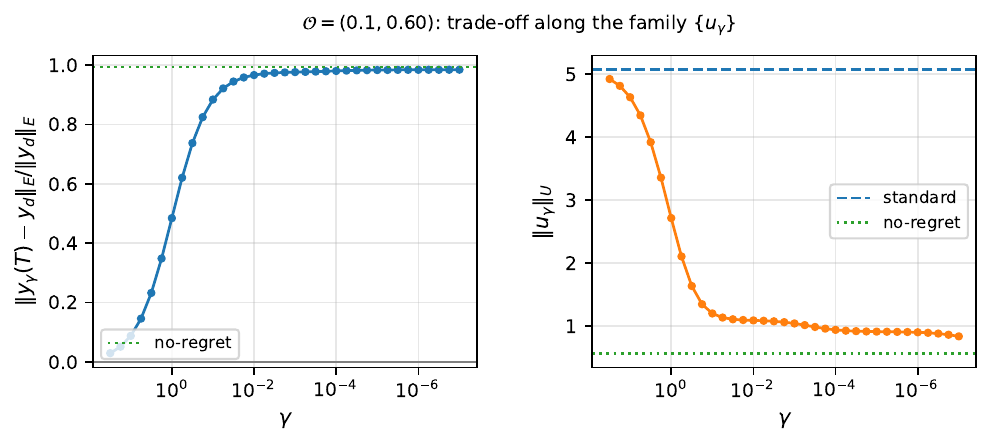}
  \caption{Experiment 2. Distance to the target (left) and norm of the
    control (right) along the family $\{u_\gamma\}$.}
  \label{fig:exp2_pareto}
\end{figure}

\begin{figure}[htbp]
  \centering
  \includegraphics[width=\linewidth]{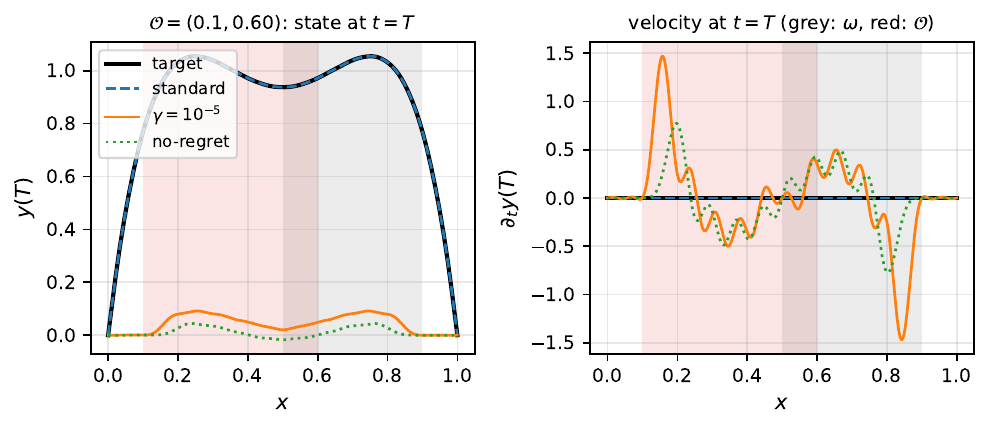}
  \caption{Experiment 2. Final state and velocity under the standard
    control and the low-regret control with $\gamma=10^{-5}$; the latter
    is nearly zero.}
  \label{fig:exp2_state}
\end{figure}

For small $\gamma$ the low-regret control is nearly zero
(Figure~\ref{fig:exp2_state}): for $\gamma=10^{-5}$, $\|u^N_\gamma\|_U=0.912$
against $5.068$, with a relative tracking error of $98\%$ and a nominal
gain of $-0.23$ against $-7.16$. When $\mathcal O$ is large, almost any
action of the control is visible to the perturbation, and the only way to
have a small regret is to do almost nothing. The family $\{u_\gamma\}$
interpolates between the two extremes (Figure~\ref{fig:exp2_pareto}): for
$\gamma=1$ the control keeps $77\%$ of the nominal gain and reduces the
sensitivity by a factor $2$; for $\gamma=10^{-2}$ it keeps only $7\%$ of
the gain but is $94$ times less sensitive, with $\rho^*=12$, about three
times the energy of the target.

\begin{table}[htbp]
  \centering
  \begin{tabular}{lccccc}
    \hline
    control & $\|y(T)-y_d\|_G/\|y_d\|_G$ & $\|u\|_U$ & $\|\Lambda^Nu\|_{Y^N}$ & $J(u,0)-J(0,0)$ & $\rho^*$ \\
    \hline
    standard          & $0.0000$ & $5.068$ & $3.670$             & $-7.1635$ & $1.952$ \\
    $\gamma=10^{0}$   & $0.4846$ & $2.714$ & $1.841$             & $-5.4814$ & $2.977$ \\
    $\gamma=10^{-2}$  & $0.9666$ & $1.090$ & $3.922\cdot10^{-2}$ & $-0.4705$ & $12.00$ \\
    $\gamma=10^{-5}$  & $0.9836$ & $0.912$ & $3.390\cdot10^{-4}$ & $-0.2332$ & $687.7$ \\
    \hline
  \end{tabular}
  \caption{Experiment 2, $\mathcal O=(0.1,0.6)$, $N=30$. Same quantities as
    in Table~\ref{tab:exp1}.}
  \label{tab:exp2}
\end{table}

\subsection{Experiment 3: convergence in $N$}

We return to $\mathcal O=(0.1,0.15)$ and test Theorem~\ref{thm:convergence}.
Since the continuous control $u_\gamma$ is not available in closed form, we
use as a substitute the discrete control $u^{N_{\rm ref}}_\gamma$ computed
with $N_{\rm ref}=480$ modes, and for $N=15,30,60,120,240$ and
$\gamma\in\{1,10^{-2},10^{-5}\}$ we measure
\[
e_N=\|u^N_\gamma-u^{N_{\rm ref}}_\gamma\|_U ,
\]
all controls being compared in $U=L^2(0,T;L^2(\omega))$ after extending
$u^N_\gamma$ by zero in the modes $k>N$.

To interpret $e_N$ it is useful to split it into two parts. Write
$P^N$ for the truncation to the first $N$ modes, so that
$P^Nu^{N_{\rm ref}}_\gamma\in U^N$ is the natural candidate for an
approximation of $u_\gamma$ in $U^N$, and let
\[
t_N=\|(I-P^N)\,u^{N_{\rm ref}}_\gamma\|_U
\]
be the corresponding truncation error. Then
\begin{equation}\label{eq:split}
e_N\ \le\ \underbrace{\|u^N_\gamma-P^Nu^{N_{\rm ref}}_\gamma\|_U}_{\text{error of the discrete problem}}
\ +\ \underbrace{t_N}_{\text{truncation error}} ,
\end{equation}
and $t_N\le e_N$ as well, since $(I-P^N)u^N_\gamma=0$. The truncation
error $t_N$ is the price of representing the control with $N$ modes, and
no method based on $U^N$ can do better than it; the first term in
\eqref{eq:split} measures how far the minimiser of the discrete functional
is from the truncation of the exact minimiser, that is, the effect of
discretising the state equation and the constraint operator $\Lambda$.

\begin{figure}[htbp]
  \centering
  \includegraphics[width=0.8\linewidth]{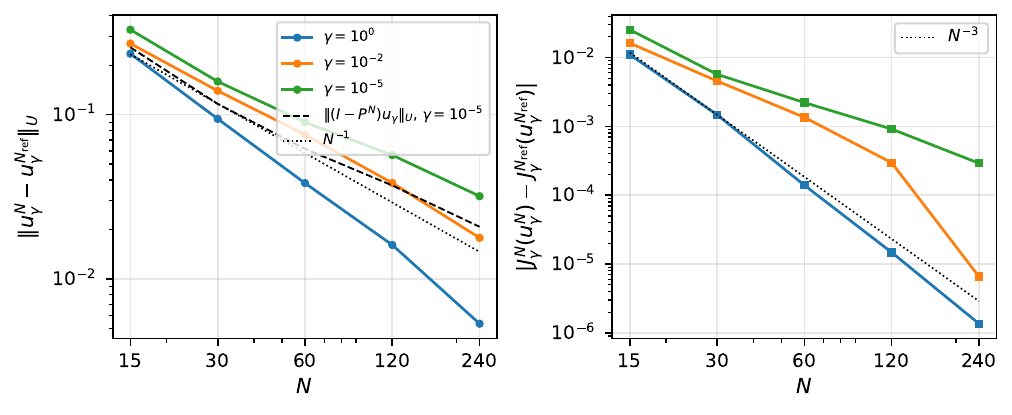}
    \caption{Experiment 3. Left: error $e_N$ (solid) and truncation error
    $t_N$ for $\gamma=10^{-5}$ (dashed) against $N$, with the reference
    slope $N^{-1}$. Right: error in the value of the functional, with the
    reference slope $N^{-3}$.}
  \label{fig:expN}
\end{figure}

Table~\ref{tab:expN} and Figure~\ref{fig:expN} report $e_N$ and $t_N$.
Three facts are visible. First, $e_N$ decreases at a rate close to $1$ in
$N$ for the three values of $\gamma$: this is the convergence of
Theorem~\ref{thm:convergence}, and the rate does not depend on $\gamma$.
Second, the ratio $t_N/e_N$ is close to $1$ for $\gamma=1$ and between
$0.65$ and $0.8$ for $\gamma=10^{-5}$: most of the error is truncation
error. In other words, the discrete problem essentially returns
the truncation of the exact control.  Third, the convergence is
algebraic rather than spectral, because the control is the restriction to
$\omega$ of a free wave whose Fourier coefficients decay only
algebraically (the target has nonzero second derivatives at the
boundary, and $\omega$ has a boundary inside $\Omega$); this is a
limitation of the spectral basis for this particular data.
\begin{table}[htbp]
  \centering
  \small\setlength{\tabcolsep}{3.5pt}
  \renewcommand{\arraystretch}{0.78}
  \begin{tabular}{rccc|ccc|ccc}
    \hline
    & \multicolumn{3}{c|}{$\gamma=1$} & \multicolumn{3}{c|}{$\gamma=10^{-2}$} & \multicolumn{3}{c}{$\gamma=10^{-5}$} \\
    $N$ & $e_N$ & rate & $t_N/e_N$ & $e_N$ & rate & $t_N/e_N$ & $e_N$ & rate & $t_N/e_N$ \\
    \hline
     15 & $2.35\cdot10^{-1}$ & --   & 1.00 & $2.71\cdot10^{-1}$ & --   & 0.95 & $3.29\cdot10^{-1}$ & --   & 0.78 \\
     30 & $9.43\cdot10^{-2}$ & 1.32 & 0.99 & $1.40\cdot10^{-1}$ & 0.96 & 0.81 & $1.59\cdot10^{-1}$ & 1.05 & 0.73 \\
     60 & $3.83\cdot10^{-2}$ & 1.30 & 0.99 & $7.55\cdot10^{-2}$ & 0.89 & 0.78 & $9.00\cdot10^{-2}$ & 0.82 & 0.69 \\
    120 & $1.61\cdot10^{-2}$ & 1.25 & 0.99 & $3.83\cdot10^{-2}$ & 0.98 & 0.86 & $5.67\cdot10^{-2}$ & 0.67 & 0.65 \\
    240 & $5.33\cdot10^{-3}$ & 1.59 & 0.99 & $1.78\cdot10^{-2}$ & 1.11 & 0.97 & $3.19\cdot10^{-2}$ & 0.83 & 0.65 \\
    \hline
  \end{tabular}
  \caption{Experiment 3. Error $e_N=\|u^N_\gamma-u^{N_{\rm ref}}_\gamma\|_U$
    of the discrete low-regret control with respect to the reference
    computed with $N_{\rm ref}=480$ ($\|u_\gamma\|_U\approx5.06$), local
    rate of convergence in $N$, and fraction of the error due to
    truncation, $t_N/e_N$ with $t_N=\|(I-P^N)u^{N_{\rm ref}}_\gamma\|_U$.
    The row $N=240$ is affected by the proximity to the reference.}
  \label{tab:expN}
\end{table}

\subsection{Experiment 4: the role of the control weight $M$}

\begin{figure}[htbp]
  \centering
  \includegraphics[width=\linewidth]{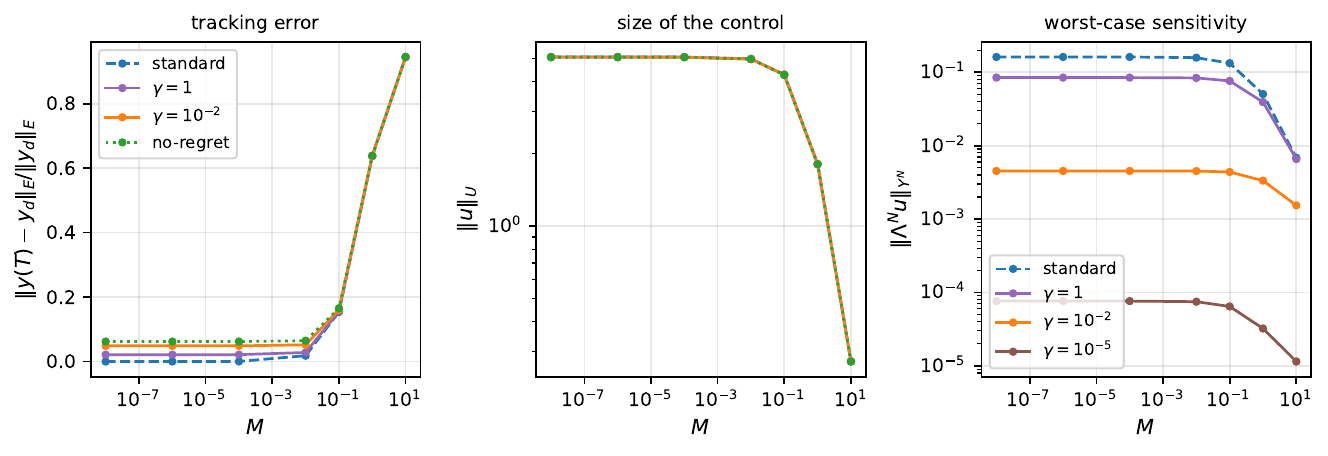}
  \caption{Experiment 4. Tracking error (left), norm of the control
    (centre) and worst-case sensitivity (right) as functions of $M$, for
    the standard control and the low-regret controls with $\gamma=1$,
    $10^{-2}$ and $10^{-5}$. In the central panel the curves are
    indistinguishable.}
  \label{fig:expM}
\end{figure}

The experiments above use $M=10^{-8}$, so that the functional is essentially
a pure tracking functional. To see what the weight on the control changes,
we repeat Experiment~1 ($\mathcal O=(0.1,0.15)$, $N=30$) for
$M=10^{-8},10^{-6},\dots,10$. Table~\ref{tab:expM} and
Figure~\ref{fig:expM} summarise the result.

\begin{table}[htbp]
  \centering
  \small\setlength{\tabcolsep}{4pt}
  \renewcommand{\arraystretch}{0.85}
  \setlength{\abovecaptionskip}{3pt}
  \setlength{\belowcaptionskip}{0pt}
  \begin{tabular}{cccccc}
    \hline
    & & & & \multicolumn{2}{c}{$\rho^*$} \\
    $M$ & $\|y(T)-y_d\|_G/\|y_d\|_G$ & $\|u_{\rm std}\|_U$ & $\|\Lambda^Nu_{\rm std}\|_{Y^N}$ & std. & $\gamma=10^{-2}$ \\
    \hline
    $10^{-8}$ & $0.0000$ & $5.068$ & $1.62\cdot10^{-1}$ & $44.3$ & $1579$ \\
    $10^{-6}$ & $0.0000$ & $5.068$ & $1.62\cdot10^{-1}$ & $44.3$ & $1579$ \\
    $10^{-4}$ & $0.0002$ & $5.067$ & $1.62\cdot10^{-1}$ & $44.3$ & $1578$ \\
    $10^{-2}$ & $0.0180$ & $4.975$ & $1.58\cdot10^{-1}$ & $44.4$ & $1555$ \\
    $10^{-1}$ & $0.1535$ & $4.276$ & $1.33\cdot10^{-1}$ & $45.6$ & $1383$ \\
    $1$       & $0.6374$ & $1.812$ & $5.06\cdot10^{-2}$ & $51.6$ & $780$  \\
    $10$      & $0.9451$ & $0.272$ & $6.85\cdot10^{-3}$ & $57.5$ & $256$  \\
    \hline
  \end{tabular}
  \caption{Experiment 4, $\mathcal O=(0.1,0.15)$, $N=30$. Dependence on the
    control weight $M$ of the tracking error, the norm and the worst-case
    sensitivity of the standard control, and of the threshold $\rho^*$ of
    the standard and of the low-regret control with $\gamma=10^{-2}$.}
  \label{tab:expM}
\end{table}

Three regimes appear. For $M\le10^{-4}$ nothing changes: the control weight
is below the resolution of the other terms of the functional, and the
values of Table~\ref{tab:exp1} are recovered to three digits. This shows
that the conclusions of Experiments~1 and~2 do not depend on the
particular small value of $M$ used there. For $M$ between $10^{-2}$ and
$10^{-1}$ the weight starts to matter: the standard control no longer
reaches the target (tracking error $1.8\%$, then $15\%$), its norm
decreases, and so does its sensitivity, so that the robust correction
becomes a smaller perturbation of it (Figure~\ref{fig:expM}, left). For
$M\ge1$ the control cost dominates, the control is small and does little
($64\%$ and $95\%$ tracking error), and the regret problem becomes
trivial: the standard and the low-regret controls are indistinguishable
in norm and differ very little in tracking error.

\section*{Conclusions}

We have revisited Lions' no-regret and low-regret controls for the wave
equation with an unknown, spatially localised perturbation of the initial
data, with two goals: to sharpen the continuous theory and to give a
numerical method with a convergence proof.

On the continuous side, the regret is affine in the unknown data
(Lemma~\ref{lem1}), so the no-regret control is the minimiser of the
nominal cost on the kernel of a bounded operator $\Lambda$
(Proposition~\ref{prop:nr}), and the low-regret control is its Tikhonov
penalization. This structure gives the strong convergence $u_\gamma\to u$
in $U$ without any assumption (Lemma~\ref{le2}), improving the weak
convergence of \cite[Theorem~2.8]{nak}. Under a regional observability
inequality (Theorem~\ref{th4}), for which geometric sufficient conditions
are known \cite{DEZ}, the
Lagrange multiplier lies in the energy space $H^1_0(\Omega)\times L^2(\Omega)$
and is unique; without it, a singular optimality system still holds with a
multiplier in a completion of the space of uncertainties
(Remark~\ref{rk_noobs}).

On the numerical side, the no-regret problem does not survive the
 spectral Galerkin discretization: the discrete no-regret control is
 identically zero (Lemma~\ref{lem:uN_zero}), because the projection on
 $N$ modes does not preserve the support of the perturbations. The
 low-regret relaxation, on the contrary, is stable: the discrete
 low-regret controls exist, are unique and satisfy a discrete optimality
 system (Theorem~\ref{th_disc_lr}), and the key commutation property of
 the spectral discretization, namely that the discrete state and adjoint
 are exact spectral projections of the continuous ones
 (Lemma~\ref{lem:commutation}), yields the strong convergence
 $u^N_\gamma\to u_\gamma$ as $N\to\infty$ for every fixed $\gamma$
 (Theorem~\ref{thm:convergence}), and hence the convergence to the
 no-regret control along a sequence $\gamma(N)\to0$. The optimality
 system also shows that the discrete controls have an explicit form in
 time, so that they are obtained from a $2N\times2N$ linear system with
 no iterative solver.

 Extensions  to boundary control and to other discretizations (finite
elements or finite differences, where spurious high-frequency modes are
known to spoil observability and where the commutation property fails) are
natural next steps.


\section*{Declarations}

\textbf{Use of AI tools.} During the preparation of this manuscript the
authors used Claude (Anthropic) as an assistant for revising the
presentation of some proofs, drafting parts of the text, and writing
and testing the numerical scripts used in Section~6. 

\end{document}